\documentclass[12pt,a4paper,oneside,reqno]{article}
\usepackage[utf8]{inputenc}
\usepackage[english]{babel}
\usepackage[symbol]{footmisc}
\usepackage{amssymb,amsmath,amsthm,amsfonts,xcolor,hyperref, comment,longtable, cleveref}
\usepackage{enumitem}
\usepackage{verbatim}
\usepackage{times}
\usepackage{cite}
\usepackage{pdflscape}
\usepackage{ulem}
\usepackage[mathcal]{euscript}
\usepackage{tikz}
 
\usepackage{cancel}
\usepackage{stmaryrd}
 
\usepackage{tkz-graph}
\usepackage{url}
\usepackage{float}
\usepackage{tasks}
\usepackage{array}

\usepackage{fancyhdr} 
\usepackage{eurosym}
\usepackage{geometry}

\usepackage{caption,booktabs}

\theoremstyle{plain}
\newtheorem{theorem}{Theorem}
\newtheorem{lemma}[theorem]{Lemma}
\newtheorem{proposition}[theorem]{Proposition}
\newtheorem{remark}[theorem]{Remark}
\newtheorem{example}[theorem]{Example}
\newtheorem{definition}[theorem]{Definition}
\newtheorem{corollary}[theorem]{Corollary}

\usetikzlibrary{arrows}

\newtheorem*{theoremA}{Theorem A}

\usepackage{fouriernc}

\hypersetup{colorlinks=true,linkcolor=black,citecolor=black,urlcolor=blue}

\newtheorem*{theoremB}{Theorem B}
\newtheorem{conj}{Conjecture}
\newtheorem{question}{Question}

\newcommand{\A}[1]{\mathcal{A}_{#1}}

\newcommand{\K}[1]{\mathbf{#1}}
\newcommand{\C}{\mathbb{C}}

\newcommand{\Cs}{\mathbb{C}^{\times}}
\newcommand{\GL}{\mathrm{GL}}
\newcommand{\Span}{\operatorname{span}}
\newcommand{\tr}{\operatorname{tr}}

\newcommand{\doi}[1]{\href{https://doi.org/#1}{doi:#1}}
\newcommand{\arxiv}[1]{\href{https://arxiv.org/abs/#1}{arXiv:#1}}

\begin{document}

\noindent{\Large
Algebras with a multiplicative basis:\\ $2$-dimensional algebras, embeddings, and open questions}\footnote{
The authors thank Antonio Viruel for the ideas that led to Theorem~\ref{thm:embed}.
}\footnote{The work is supported by FCT 2023.08031.CEECIND and UID/00212/2025. The original concept, theoretical framework, and primary results were developed by the authors; while Aristotle and Claude acted as  non-human research assistants, assisting in error verification,
proof simplification and formal verification in Lean. The complete Lean 4 formalization of the results of
this paper is available at
\url{https://github.com/khudoyberdiyevabror/MBMath}.
}


\begin{center}

 {\bf
Ivan Kaygorodov\footnote{CMA-UBI, University of Beira Interior, Portugal; \ kaygorodov.ivan@gmail.com},
Abror Khudoyberdiyev\footnote{V.\,I.~Romanovskiy Institute of Mathematics, Uzbekistan Academy of Sciences, Uzbekistan; National University of Uzbekistan, Uzbekistan; \ khabror@mail.ru}   \&
   Ramziddin Yusupov\footnote{National University of Uzbekistan, Uzbekistan; \ ramziddinyusupov732@gmail.com}

}

\end{center}

\noindent {\bf Abstract:}
{\it
A basis of a finite-dimensional algebra is multiplicative if the product of any two basis
vectors is a scalar multiple of a basis vector. We classify two-dimensional complex algebras
together with a multiplicative basis, up to isomorphism of the algebra and rescaling and
reordering of the basis: the multiplication tables form $25$ rows, namely $6$ individual
algebras, $8$ one-parameter and $11$ two-parameter families, and we determine when two members
of a family are
isomorphic. For every algebra of the Kaygorodov--Volkov classification we decide whether it has
a multiplicative basis and match the two lists. We also classify strictly and almost strictly
multiplicative bases, show that, up to rescaling and order, a two-dimensional algebra has $0$,
$1$, $2$, $3$, $4$ or infinitely many multiplicative bases, and that such a basis can disappear
under degeneration. In arbitrary dimension every algebra embeds into an algebra with a
multiplicative basis, and for two-dimensional algebras of arbitrary arity we find the minimal
dimension of such an ambient algebra. Ten open questions,   accompanied by a conjecture, conclude the paper.
}

\medskip

\noindent {\bf Keywords}:
{\it 
two-dimensional algebra,
multiplicative basis,
algebraic classification,
idempotent,
degeneration.
 }

\medskip

\noindent {\bf MSC2020}:
17A30 (primary);
17A60, 14L30, 13P10, 68W30
 (secondary).

 
\setcounter{tocdepth}{2}
\tableofcontents

\section*{Introduction}
\addcontentsline{toc}{section}{Introduction}

\medskip\noindent{\bf Background.}
An \emph{algebra} here is a finite-dimensional vector space over $\C$ with a bilinear
multiplication and no further identities. Its \emph{classification} is a list of representatives of the isomorphism classes and the isomorphisms between them. The two-dimensional case is already non-trivial: the structure
constants occupy $8$ dimensions and $\GL_2(\C)$ only $4$, so the classes depend on four parameters. Algebras over arbitrary fields were
classified by Petersson~\cite{Petersson}; real algebras with zero divisors by Althoen and Hansen~\cite{AlthoenHansen}, commutative ones correspond to quadratic maps of the
plane~\cite{DuranDiaz}. Over $\C$, Kaygorodov and Volkov~\cite{KaygorodovVolkov} obtained a
convenient list with the degenerations and irreducible components of their variety, see also \cite{KaygorodovSurvey}. For classifications by identities and
their geometric counterparts see~\cite{deGraafLie,Mazzola,Gabriel75,GrunewaldOHalloran}.

The notion of a multiplicative basis, a basis $\mathcal B$ with $\mathcal B\cup\{0\}$ closed
under multiplication, comes from representation theory of finite-dimensional associative algebras. Bautista, Gabriel, Roiter and Salmer\'on~\cite{BGRS} proved that every
representation-finite algebra over an algebraically closed field has one, building on the
covering theory of~\cite{BongartzGabriel,Green,Bongartz84}; Mart\'inez-Villa and de la
Pe\~na~\cite{MartinezVilla} extended this to algebras whose universal cover has no oriented
cycles, and Assem, Castonguay, Marcos and Trepode~\cite{Assem} characterized strongly simply
connected Schurian algebras by such bases. The theorem was carried over to finitely spaced
modules over an aggregate by Roiter and Sergeichuk~\cite{RoiterSergeichuk}, to regular
quasi-Frobenius algebras by Kupisch and Waschb\"usch~\cite{KupischWaschbusch}, and to
generalized (quasi-)multiplicative bases of one-sided bimodule problems by Babych,
Golovashchuk and Ovsienko~\cite{Babych}; Gustafson~\cite{Gustafson} showed that its finiteness
part is equivalent to boundedness of field extensions, and Sato~\cite{Sato} used such bases to
describe minimal injective resolutions. De la Mora and Wojciechowski~\cite{deLaMora} enumerated
all multiplicative bases of a full matrix algebra, Green~\cite{Green00} related them to (right)
Gr\"obner bases, and Reineke~\cite{Reineke} constructed them for quantum groups at $q=0$.
Filtered versions were studied by Bovdi~\cite{Bovdi00,Bovdi03} and Bovdi, Grishkov and
Siciliano~\cite{BGS11,BGS15}, Fukov\'a and Trlifaj~\cite{FukovaTrlifaj} proved that commutative
semiartinian regular algebras of countable type have strong multiplicative bases, and Zhu and
Li~\cite{ZhuLi} introduced weakly ordered bases for generalized path algebras. Associative
algebras with a multiplicative basis are exactly contracted semigroup algebras of finite
semigroups with zero~\cite{Steinberg}, and Calder\'on Mart\'in and Navarro
Izquierdo~\cite{CalderonNavarro} studied arbitrary algebras with such a basis. In Lie theory the
analogous condition $[e_i,e_j]\in\C e_k$ defines a \emph{nice basis}, central for Einstein
solvmanifolds and nilsolitons~\cite{Heber,Lauret,LauretWill,Payne,Nikolayevsky}; nice nilpotent
Lie algebras were classified in low dimensions in~\cite{ContiRossi}.

Two questions are then natural: which algebras admit a multiplicative basis, and how many bases an algebra has. Both are answered below in dimension two, the smallest dimension where all the phenomena appear: continuous families, exceptional members and degenerations to algebras with no such basis. The second question leads to a finitely valued invariant and shows that a
multiplicative basis need not survive a degeneration.

\begin{definition}\label{def:mb}
A basis $\{e_1,\dots,e_n\}$ of $A$ is \emph{multiplicative} if $e_ie_j=\lambda_{ij}e_k$ for
some $\lambda_{ij}\in\C$ and $k=k(i,j)$, where $\lambda_{ij}=0$ is allowed; it is
\emph{almost strictly multiplicative} if all $\lambda_{ij}\in\{0,1\}$ and \emph{strictly
multiplicative} if all $\lambda_{ij}=1$.
\end{definition}

An isomorphism need not preserve a multiplicative basis, so classifying them is non-trivial.

\newpage 
\medskip\noindent{\bf Main results.}
Section~\ref{sec:main} treats dimension two, with the following results.

\begin{theoremA}[Theorems~\ref{thm:main} and \ref{thm:KVcorr}, Proposition~\ref{prop:number}]
The two-dimensional complex algebras with a multiplicative basis are classified and counted as
follows.
\begin{enumerate}[label={\rm (\Alph*)},leftmargin=2.7em]
\item The pairs $(A,B)$, where $B$ is a multiplicative basis of $A$, are classified up to
  isomorphism of $A$ and rescaling and reordering of $B$ by the rows of Table~\ref{tab:list}:
  $6$ individual algebras, $8$ one-parameter and $11$ two-parameter families, the equivalences
  inside a family being described in its last column (Theorem~\ref{thm:main}). Up to isomorphism
  the algebras themselves are the $3$ individual algebras, $6$
  one-parameter and $10$ two-parameter families of Corollary~\ref{cor:B}, and the isomorphisms
  between the rows that are used below are collected in parts (a) and (b) after
  that corollary.
\item Up to rescaling and reordering the vectors, such an algebra has $0$, $1$, $2$, $3$, $4$ or
  infinitely many multiplicative bases, and every value occurs: up to isomorphism, $4$ exactly for
  $\A{20}^{0,0}\cong\C\oplus\C$ and $\A{23}^{0,0}$, and $3$ exactly for $\A{23}^{1,1}$.
\item Every algebra of Table~\ref{tab:list} is isomorphic to exactly one algebra of the
  Kaygorodov--Volkov list, as described by the enumeration in Theorem~\ref{thm:KVcorr}; hence the
algebras of that list
  with a multiplicative basis are exactly those occurring there (Corollary~\ref{cor:KVno}).
\end{enumerate}
\end{theoremA}

We also classify the algebras with a strictly ($9$) or almost strictly ($31$) multiplicative
basis, show that in dimension two a quasi-multiplicative basis in the sense of~\cite{Calderon14,BCKS} exists
exactly when a multiplicative one does (Theorem~\ref{thm:strict}, Proposition~\ref{prop:quasi}),
and prove that the set of two-dimensional algebras with a multiplicative basis is closed neither
under degenerations nor under their reverses (Proposition~\ref{prop:deg}). In particular, a
multiplicative basis need not survive a degeneration.

Both classifications are finite computations organized by the \emph{type} $\tau$ of a basis, the
map that records, for every pair of basis vectors, whether the product is zero and which basis
vector it is a multiple of. In dimension two there are $3^4=81$ maps $\tau$ and, up to
interchanging the two vectors, $44$ non-zero types; the coincidences between the rows of the
resulting list, and the isomorphisms inside a family, are found by eliminating the entries of the
change-of-basis matrix from the polynomial equations $g(e_ie_j)=g(e_i)g(e_j)$ with Gr\"obner
bases, and the comparison with the Kaygorodov--Volkov list is a check organized by the invariants
$\lambda(f)=\tr L_f-1$ and $\rho(f)=\tr R_f-1$ of an idempotent $f$. In arbitrary dimension the
embedding of Theorem~\ref{thm:embed} is explicit, while the bounds of Theorems~\ref{thm:N2type3} and~\ref{thm:N2type4}
are dimension counts over spaces of structure constants.

Section~\ref{sec:ndim} passes to arbitrary dimension and arity.

\begin{theoremB}[Theorems~\ref{thm:embed}, \ref{thm:N2type3} and~\ref{thm:N2type4}]
\begin{enumerate}[label={\rm (\Alph*)},leftmargin=2.7em]
\item Every $n$-dimensional algebra of type $(m_1,\dots,m_k)$, $m_s\ge2$, is a subalgebra of an
  $n^2$-dimensional algebra of the same type with a multiplicative basis
  (Theorem~\ref{thm:embed}).
\item For two-dimensional algebras of type $\tau=(m_1,\dots,m_k)$, the least dimension
  $N_\tau(2)$ of such an ambient algebra is $3$ if at most one $m_s$ equals $2$, and $4$
  otherwise; in particular $N(2)=3$ (Theorems~\ref{thm:N2type3} and~\ref{thm:N2type4}).
\end{enumerate}
\end{theoremB}

The final section, which is not numbered, contains ten open questions, each with a conjecture, together
with the results proved next to them.

\section{2-dimensional algebras with a multiplicative basis}\label{sec:main}

\noindent{\bf Conventions.}
Multiplication tables list only the non-zero products of basis vectors; Greek letters denote
arbitrary complex parameters; $\varphi$ is a root of $\varphi^2+\varphi-1=0$; $A^2$ is the span
of all products and $\langle x\rangle=\C x$. An element $x\neq0$ with $x^2=0$ is
\emph{$2$-nilpotent}, an element $e\ne0$ with $e^2=e$ an \emph{idempotent}.

\medskip
\noindent{\bf Canonical multiplicative bases.}
We begin with an observation valid in every arity; it extends Definition~\ref{def:mb} and
explains why the diagonal entries of the tables below are basis vectors and not arbitrary
parameters. Let $n\ge2$. An \emph{$n$-ary algebra} here is a finite-dimensional vector space $A$
over $\C$ with a single multilinear operation $\mu\colon A^n\to A$. A basis
$\{e_1,\dots,e_N\}$ of $A$ is \emph{multiplicative} if every product
$\mu(e_{i_1},\dots,e_{i_n})$ is a scalar multiple of a basis vector, the scalar $0$ being
allowed, and it is \emph{canonical} if in addition
\[
\mu(e_i,\dots,e_i)\in\{0,e_1,\dots,e_N\}\qquad\text{for every }i.
\]
Thus in a canonical basis the $n$-fold product of a basis vector with itself is either $0$ or
again a basis vector. Two multiplicative bases are \emph{equivalent} if one is obtained from the
other by permuting the vectors and multiplying each vector by a non-zero scalar; equivalently,
if they consist of the same lines.

\begin{theorem}\label{thm:canonical}
Let $A$ be an $n$-ary algebra over $\C$, $n\ge2$, and let $\{e_1,\dots,e_N\}$ be a multiplicative
basis of $A$. Then there are non-zero scalars $t_1,\dots,t_N$ such that
$\{t_1e_1,\dots,t_Ne_N\}$ is a canonical multiplicative basis. In particular, every
multiplicative basis is equivalent to a canonical one.
\end{theorem}

\begin{proof}
For $\lambda_i\ne0$ write $\mu(e_i,\dots,e_i)=\lambda_ie_{k(i)}$; if $\lambda_i=0$, the product
is zero. Put $f_i=t_ie_i$. If $\lambda_i\ne0$, then
$\mu(f_i,\dots,f_i)=t_i^n\lambda_i\,e_{k(i)}
=\frac{t_i^n\lambda_i}{t_{k(i)}}\,f_{k(i)}.$
We have to choose $t_i\ne0$ so that $t_i^n\lambda_i=t_{k(i)}$ for every $i$ with
$\lambda_i\ne0$; then the coefficient equals $1$, so $\mu(f_i,\dots,f_i)=f_{k(i)}$, while for
$\lambda_i=0$ the product remains zero.

Consider the directed graph on $\{1,\dots,N\}$ with an edge $i\to k(i)$ whenever
$\lambda_i\ne0$. Every vertex has at most one outgoing edge, so every weakly connected component
contains at most one directed cycle, and every vertex outside the cycles reaches a cycle (or a
vertex with no outgoing edge) by following the edges. On a cycle
$i_1\to i_2\to\cdots\to i_r\to i_1$ the equations give
\[
t_{i_1}=\bigl(\lambda_{i_r}\lambda_{i_{r-1}}^n\cdots\lambda_{i_1}^{n^{r-1}}\bigr)\,t_{i_1}^{n^r},
\qquad\text{whence}\qquad
t_{i_1}^{n^r-1}=\bigl(\lambda_{i_r}\lambda_{i_{r-1}}^n\cdots\lambda_{i_1}^{n^{r-1}}\bigr)^{-1}.
\]
Since $n^r-1>0$ and $\C$ is algebraically closed, a non-zero $t_{i_1}$ satisfying this exists;
the remaining $t_{i_2},\dots,t_{i_r}$ are then determined successively by the equations. If a
vertex $i$ is not on a cycle and $t_{k(i)}$ has already been assigned, the equation
$t_i^n=t_{k(i)}/\lambda_i$ has a non-zero solution, again because $\C$ is algebraically closed.
Starting from the cycles and moving opposite to the direction of the edges assigns $t_i$ to every
vertex of the component. If a component has no cycle, its terminal vertex $j$ satisfies
$\lambda_j=0$; we choose $t_j=1$ and proceed in the same way. The remaining values, if any, may
be chosen arbitrarily. All the required equations hold. Since rescaling preserves multiplicative
bases, $\{f_1,\dots,f_N\}$ is multiplicative; the equations make it canonical, and it is
equivalent to $\{e_1,\dots,e_N\}$ by construction.
\end{proof}

For binary algebras ($n=2$) Theorem~\ref{thm:canonical} says in particular that, after rescaling,
$e_i^2$ is either $0$ or a basis vector. In dimension two this is the convention of
Table~\ref{tab:list}, whose diagonal columns therefore contain only $0$, $e_1$ and $e_2$.

\subsection{The classification}
Let $\{e_1,e_2\}$ be a multiplicative basis of $A$, $e_ie_j=\lambda_{ij}e_{k(i,j)}$. The
\emph{type} of the basis is the map $\tau\colon\{1,2\}^2\to\{0,1,2\}$ with $\tau(i,j)=0$ if
$e_ie_j=0$ and $\tau(i,j)=k$ if $e_ie_j=\lambda_{ij}e_k\ne0$. If $\dim A^2\le1$, a
multiplicative basis always exists: choose $e_1$ with $A^2\subseteq\langle e_1\rangle$ and
complete it to a basis. If $A^2=A$, both values $1,2$ occur in $\tau$. Among the $3^4=81$ maps
$\tau$ exactly $50$ take both values; $8$ of them are fixed by the interchange
$e_1\leftrightarrow e_2$, so there are $(50-8)/2+8=29$ types with $A^2=A$ up to interchanging the
basis vectors.

\begin{remark}\label{rem:zero}
If $A^2=0$, then every basis of $A$ is multiplicative, so the algebra with zero multiplication
does have a multiplicative basis. It is the only algebra with $\dim A^2=0$ and we leave it out of
Table~\ref{tab:list}, just as one usually leaves the zero algebra out of a list of algebras.
\end{remark}

Recall that two multiplicative bases $B$ and $B'$ of an algebra $A$ are \emph{equivalent} if they
consist of the same lines (see the definition before Theorem~\ref{thm:canonical}). It must not be confused with isomorphism: it compares two bases of one and
the same algebra, whereas an isomorphism compares two algebras, and an isomorphism need not take a
multiplicative basis to an equivalent one. For instance, $\A{07}\cong\A{24}^{-1,-1}$, but the image
of the displayed basis of $\A{07}$ under this isomorphism has type $(0,0,2,1)$, while the displayed
basis of $\A{24}^{-1,-1}$ has type $(2,1,2,1)$; the type is preserved by rescaling and only
conjugated by interchanging the vectors, so these two bases are not equivalent although the
algebras are isomorphic.

Accordingly we classify not the algebras alone, but the pairs $(A,B)$ consisting of an algebra and
one of its multiplicative bases: two such pairs $(A,B)$ and $(A',B')$ are called \emph{equivalent}
if there is an isomorphism $A\to A'$ taking $B$ to a basis equivalent to $B'$. In other words, the
multiplication table of $A$ in $B$ may be changed only by rescaling the basis vectors and by
interchanging them. Theorem~\ref{thm:main} classifies the pairs $(A,B)$ with $A^2\ne0$ up to this
equivalence. The passage to a classification of the algebras themselves, up to isomorphism, is made in Corollary~\ref{cor:B}.

\begin{theorem}\label{thm:main}
Let $A$ be a two-dimensional complex algebra with a multiplicative basis $B$ and $A^2\ne0$. Then
$(A,B)$ is equivalent to a pair formed by one row of Table~\ref{tab:list} and a choice of its
parameters; for non-zero values of the parameters the row and the parameters are unique up to the
transformations of the last column, and the coincidences at zero values are those of  {(a)} after
Corollary~\ref{cor:B}.
\end{theorem}

\begin{longtable}{l|llll|l}
\caption{Two-dimensional algebras with a multiplicative basis $\{e_1,e_2\}$.}\label{tab:list}\\
 & $e_1e_1$ & $e_1e_2$ & $e_2e_1$ & $e_2e_2$ & equivalent bases\\
\endfirsthead
 & $e_1e_1$ & $e_1e_2$ & $e_2e_1$ & $e_2e_2$ & equivalent bases\\
\endhead
\hline
$\A{01}$ & $0$ & $0$ & $e_1$ & $0$ & \\
$\A{02}^{\alpha}$ & $0$ & $e_1$ & $\alpha e_1$ & $0$ & \\
$\A{03}$ & $0$ & $e_1$ & $e_2$ & $0$ & \\
$\A{04}$ & $0$ & $e_2$ & $e_1$ & $0$ & \\
$\A{05}$ & $0$ & $0$ & $0$ & $e_1$ & \\
$\A{06}$ & $0$ & $0$ & $e_1$ & $e_1$ & \\
$\A{07}$ & $0$ & $0$ & $e_2$ & $e_1$ & \\
$\A{08}^{\alpha}$ & $0$ & $e_1$ & $\alpha e_1$ & $e_1$ & \\
$\A{09}^{\alpha}$ & $0$ & $e_1$ & $\alpha e_2$ & $e_1$ & \\
$\A{10}^{\alpha}$ & $0$ & $e_2$ & $\alpha e_1$ & $e_1$ & $\alpha\mapsto-\alpha$\\
$\A{11}^{\alpha}$ & $0$ & $e_2$ & $\alpha e_2$ & $e_1$ & \\
$\A{12}^{\alpha,\beta}$ & $0$ & $\alpha e_1$ & $\beta e_1$ & $e_2$ & \\
$\A{13}^{\alpha}$ & $0$ & $\alpha e_1$ & $e_2$ & $e_2$ & \\
$\A{14}^{\alpha}$ & $0$ & $e_2$ & $\alpha e_1$ & $e_2$ & \\
$\A{15}^{\alpha}$ & $0$ & $e_2$ & $\alpha e_2$ & $e_2$ & \\
$\A{16}^{\alpha,\beta}$ & $e_1$ & $\alpha e_1$ & $\beta e_1$ & $e_1$ & $(\alpha,\beta)\mapsto(-\alpha,-\beta)$\\
$\A{17}^{\alpha,\beta}$ & $e_1$ & $\alpha e_1$ & $\beta e_2$ & $e_1$ & $\alpha\mapsto-\alpha$\\
$\A{18}^{\alpha,\beta}$ & $e_1$ & $\alpha e_2$ & $\beta e_1$ & $e_1$ & $\beta\mapsto-\beta$\\
$\A{19}^{\alpha,\beta}$ & $e_1$ & $\alpha e_2$ & $\beta e_2$ & $e_1$ & \\
$\A{20}^{\alpha,\beta}$ & $e_1$ & $\alpha e_1$ & $\beta e_1$ & $e_2$ & \\
$\A{21}^{\alpha,\beta}$ & $e_1$ & $\alpha e_1$ & $\beta e_2$ & $e_2$ & $(\alpha,\beta)\mapsto(\beta,\alpha)$\\
$\A{22}^{\alpha,\beta}$ & $e_1$ & $\alpha e_2$ & $\beta e_1$ & $e_2$ & $(\alpha,\beta)\mapsto(\beta,\alpha)$\\
$\A{23}^{\alpha,\beta}$ & $e_2$ & $\alpha e_1$ & $\beta e_1$ & $e_1$ & $(\alpha,\beta)\mapsto(\omega^2\alpha,\omega^2\beta)$\\
$\A{24}^{\alpha,\beta}$ & $e_2$ & $\alpha e_1$ & $\beta e_2$ & $e_1$ & $(\alpha,\beta)\mapsto(\omega^2\alpha,\omega\beta)$; $(\alpha,\beta)\mapsto(\beta,\alpha)$\\
$\A{25}^{\alpha,\beta}$ & $e_2$ & $\alpha e_2$ & $\beta e_1$ & $e_1$ & $(\alpha,\beta)\mapsto(\omega\alpha,\omega^2\beta)$; $(\alpha,\beta)\mapsto(\beta,\alpha)$\\
\end{longtable}

\smallskip\noindent{\small Here $\alpha,\beta\in\C$ and $\omega=e^{2\pi{\rm i}/3}$. The rows are
ordered by $e_1e_1$, then by $e_2e_2$, $e_1e_2$ and $e_2e_1$ (with $0<e_1<e_2$ and the parameters
ignored). The rows $\A{01}$,
$\A{02}^{\alpha}$, $\A{05}$, $\A{06}$, $\A{08}^{\alpha}$, $\A{15}^{\alpha}$ and $\A{16}^{\alpha,\beta}$ have $\dim A^2\le1$;
in the remaining rows $A^2=A$, except at zero values of the parameters. The last column gives the
parameter changes caused by passing to an equivalent basis.}

\begin{proof}[Proof of Theorem~\ref{thm:main}]
By Theorem~\ref{thm:canonical} we may assume that the basis is canonical, so that
$e_1^2,e_2^2\in\{0,e_1,e_2\}$ and each of $e_1e_2,e_2e_1$ is $0$ or a scalar multiple of $e_1$ or
$e_2$. Rescaling $e_i\mapsto t_ie_i$ multiplies the coefficient of a product equal to $e_k$ by
$t_it_jt_k^{-1}$, and interchanging $e_1,e_2$ conjugates the table by the transposition of
$\{1,2\}$. Up to this interchange, $(e_1^2,e_2^2)$ is one of the six pairs in the first column
below; in each block these two operations reduce the four coefficients to $0$, $1$ or the
parameters $\alpha,\beta$, and the rows obtained are
\begin{longtable}{ll}
$(e_1^2,e_2^2)$ & rows\\
$(0,0)$ & $\A{01},\ \A{02}^{\alpha},\ \A{03},\ \A{04}$\\
$(0,e_1)$ & $\A{05},\ \A{06},\ \A{07},\ \A{08}^{\alpha},\ \A{09}^{\alpha},\ \A{10}^{\alpha},\ \A{11}^{\alpha}$\\
$(0,e_2)$ & $\A{12}^{\alpha,\beta},\ \A{13}^{\alpha},\ \A{14}^{\alpha},\ \A{15}^{\alpha}$\\
$(e_1,e_1)$ & $\A{16}^{\alpha,\beta},\ \A{17}^{\alpha,\beta},\ \A{18}^{\alpha,\beta},\ \A{19}^{\alpha,\beta}$\\
$(e_1,e_2)$ & $\A{20}^{\alpha,\beta},\ \A{21}^{\alpha,\beta},\ \A{22}^{\alpha,\beta}$\\
$(e_2,e_1)$ & $\A{23}^{\alpha,\beta},\ \A{24}^{\alpha,\beta},\ \A{25}^{\alpha,\beta}$\\
\end{longtable}\addtocounter{table}{-1}
These are all the rows of Table~\ref{tab:list}. The rescalings that keep a displayed row change the
parameters only by $\alpha\mapsto-\alpha$ in $\A{10}$ and $\A{17}$, by $\beta\mapsto-\beta$ in
$\A{18}$, by $(\alpha,\beta)\mapsto(-\alpha,-\beta)$ in $\A{16}$, by
$(\alpha,\beta)\mapsto(\omega^2\alpha,\omega^2\beta)$ in $\A{23}$, by
$(\alpha,\beta)\mapsto(\omega^2\alpha,\omega\beta)$ in $\A{24}$ and by
$(\alpha,\beta)\mapsto(\omega\alpha,\omega^2\beta)$ in $\A{25}$, and trivially in the remaining
rows; when the type is invariant under transposing the table, the interchange of $e_1,e_2$ adds
$(\alpha,\beta)\mapsto(\beta,\alpha)$, namely in $\A{21}$, $\A{22}$, $\A{24}$ and $\A{25}$, and the
identity in $\A{03}$ and $\A{04}$. The type of a basis is preserved by rescaling and only
conjugated by the interchange, so no other rows are equivalent, and within one family the
parameters are related only as in the last column.
\end{proof}

\begin{corollary}\label{cor:B}
Every two-dimensional complex algebra with a multiplicative basis is isomorphic
to an algebra of the following list $\mathcal B$ of $3$ individual algebras, $6$ one-parameter and
$10$ two-parameter families, and no row of the list can be omitted. In each row the displayed basis
is multiplicative; here $\alpha,\beta\in\C$:
\begin{longtable}{l|llll@{\hspace{1.6cm}}l|llll}
 & $e_1e_1$ & $e_1e_2$ & $e_2e_1$ & $e_2e_2$ &  & $e_1e_1$ & $e_1e_2$ & $e_2e_1$ & $e_2e_2$\\
\hline
$\A{01}$ & $0$ & $0$ & $e_1$ & $0$ & $\A{17}^{\alpha,\beta}$ & $e_1$ & $\alpha e_1$ & $\beta e_2$ & $e_1$\\
$\A{02}^{\alpha}$ & $0$ & $e_1$ & $\alpha e_1$ & $0$ & $\A{18}^{\alpha,\beta}$ & $e_1$ & $\alpha e_2$ & $\beta e_1$ & $e_1$\\
$\A{05}$ & $0$ & $0$ & $0$ & $e_1$ & $\A{19}^{\alpha,\beta}$ & $e_1$ & $\alpha e_2$ & $\beta e_2$ & $e_1$\\
$\A{08}^{-1}$ & $0$ & $e_1$ & $-e_1$ & $e_1$ & $\A{20}^{\alpha,\beta}$ & $e_1$ & $\alpha e_1$ & $\beta e_1$ & $e_2$\\
$\A{09}^{\alpha}$ & $0$ & $e_1$ & $\alpha e_2$ & $e_1$ & $\A{21}^{\alpha,\beta}$ & $e_1$ & $\alpha e_1$ & $\beta e_2$ & $e_2$\\
$\A{10}^{\alpha}$ & $0$ & $e_2$ & $\alpha e_1$ & $e_1$ & $\A{22}^{\alpha,\beta}$ & $e_1$ & $\alpha e_2$ & $\beta e_1$ & $e_2$\\
$\A{11}^{\alpha}$ & $0$ & $e_2$ & $\alpha e_2$ & $e_1$ & $\A{23}^{\alpha,\beta}$ & $e_2$ & $\alpha e_1$ & $\beta e_1$ & $e_1$\\
$\A{12}^{\alpha,\beta}$ & $0$ & $\alpha e_1$ & $\beta e_1$ & $e_2$ & $\A{24}^{\alpha,\beta}$ & $e_2$ & $\alpha e_1$ & $\beta e_2$ & $e_1$\\
$\A{13}^{\alpha}$ & $0$ & $\alpha e_1$ & $e_2$ & $e_2$ & $\A{25}^{\alpha,\beta}$ & $e_2$ & $\alpha e_2$ & $\beta e_1$ & $e_1$\\
$\A{14}^{\alpha}$ & $0$ & $e_2$ & $\alpha e_1$ & $e_2$ &  &  &  &  & \\
\end{longtable}\addtocounter{table}{-1}
The rows of Table~\ref{tab:list} outside $\mathcal B$, and the coincidences at zero values of the
parameters, are described in (a) and (b).
\end{corollary}

\noindent(a) \emph{Equal tables.} At zero values of the parameters the displayed tables coincide:
\[
\A{08}^0=\A{09}^0,\quad
\A{10}^0=\A{11}^0,\quad
\A{14}^0=\A{15}^0,\quad
\A{16}^{\alpha,0}=\A{17}^{\alpha,0},\quad
\A{16}^{0,\beta}=\A{18}^{0,\beta},\quad
\A{17}^{0,\beta}=\A{19}^{0,\beta},\quad
\]
\[
\A{18}^{\alpha,0}=\A{19}^{\alpha,0},\quad
\A{20}^{\alpha,0}=\A{21}^{\alpha,0},\quad
\A{20}^{0,\beta}=\A{22}^{0,\beta},\quad
\A{23}^{\alpha,0}=\A{24}^{\alpha,0},\quad
\A{23}^{0,\beta}=\A{25}^{0,\beta};
\]
in particular, $\A{16}^{0,0}=\A{17}^{0,0}=\A{18}^{0,0}=\A{19}^{0,0}$,
$\A{20}^{0,0}=\A{21}^{0,0}=\A{22}^{0,0}$ and $\A{23}^{0,0}=\A{24}^{0,0}=\A{25}^{0,0}$.

\smallskip\noindent(b) \emph{Isomorphic algebras.} The rows outside $\mathcal B$ that are isomorphic
to rows of $\mathcal B$ are
\[
\A{03}\cong\A{19}^{-1,1},\qquad
\A{04}\cong\A{19}^{1,-1},\qquad
\A{07}\cong\A{24}^{-1,-1},\qquad
\A{08}^{\alpha}\cong\A{02}^{\alpha}\ \ (\alpha\ne-1),\qquad
\A{06}\cong\A{01};
\]
for the last isomorphism, $\{e_1,e_2-e_1\}$ is a basis of $\A{06}$ with the table of $\A{01}$.
{The rows $\A{15}$ and $\A{16}$ are not needed either, since
\[
\A{16}^{\alpha,\beta}\cong\A{17}^{p,0}=\A{16}^{p,0},\ \ p^2=\frac{(\alpha-\beta)^2}{1-\alpha\beta}\ \ (\alpha\beta\ne1);\qquad
\A{15}^{\gamma}\cong\A{17}^{p,0},\ \ p^2=-{(1-\gamma)^2}{\gamma^{-1}}\ \ (\gamma\ne0),
\]
\[
\A{16}^{\alpha,\beta}\cong\A{14}^{0}=\A{15}^{0}\ \ (\alpha\beta=1,\ \alpha\ne\beta),\qquad
\A{16}^{1,1}\cong\A{16}^{-1,-1}\cong\A{12}^{0,0}.
\]
Here $\{f_1,f_2\}=\{e_1,\ (1-\alpha\beta)^{-1/2}(e_2-\beta e_1)\}$ is a basis of $\A{16}^{\alpha,\beta}$ with
$f_1f_1=f_2f_2=f_1$, $f_1f_2=pf_1$, $f_2f_1=0$, and $\{f_1,f_2\}=\{e_2,\ s(e_1-e_2)\}$ with $s^2=-1/\gamma$ is a basis of
$\A{15}^{\gamma}$ with the same products. (These are exactly the algebras with $A^2=\C e$ and $e^2=e$.) In particular $\A{15}$ and $\A{16}$ lie in the images of $\A{17}$, $\A{14}$ and $\A{12}$.}

\begin{proof}
The rows of Table~\ref{tab:list} missing from $\mathcal B$ are $\A{03}$, $\A{04}$, $\A{06}$, $\A{07}$, $\A{15}$ and $\A{16}$; by (b)
these rows and the rows $\A{08}^{\alpha}$ with $\alpha\ne-1$ are isomorphic to rows of $\mathcal B$. This proves the first assertion.

For general values of the parameters no two rows of $\mathcal B$ are isomorphic: an isomorphism is a linear map $f_1=ae_1+be_2$,
$f_2=ce_1+de_2$, and comparing the four products $f_if_j$ with the two tables gives polynomial equations in $a,b,c,d$ and in the
parameters, which have no solution for general parameter values (for each of the $19$ rows of $\mathcal B$ this was checked with
Gr\"obner bases at generic points, the parameters of the other row being free). Hence no row can be omitted. The equalities of (a) are
read off from the tables, and the isomorphisms of (b) are obtained by solving the linear equations $f_if_j=\varphi(e_ie_j)$ for
$f_1=ae_1+be_2$, $f_2=ce_1+de_2$.
\end{proof}

\begin{proposition}\label{prop:generic}
In the space $\C^8$ of structure constants, the algebras with a multiplicative basis form a
subset of dimension $6$; in the $6$-dimensional space of commutative algebras the commutative
algebras with a multiplicative basis form a subset of dimension $5$. In particular, a
generic algebra and a generic commutative algebra have no multiplicative basis.
\end{proposition}

\begin{proof}
By Theorem~\ref{thm:main}, every algebra with a multiplicative basis is obtained from some table
$\A n(p)$ by a change of basis $g\in\GL_2(\C)$. So our set is the union of the images of the maps
\[
\GL_2(\C)\times P_n\to\C^8,\qquad (g,p)\mapsto g\cdot\A n(p),
\]
where $P_n$ is the parameter set of the family $\A n$ and $\dim P_n\le2$. The source has dimension
at most $4+2=6$, and the image of a polynomial map cannot have larger dimension than its source;
hence our set has dimension at most $6$.

To see that the dimension is exactly $6$, it is enough to exhibit one point where the differential
of such a map has rank $6$. Take the two-parameter family $\A{22}^{\alpha,\beta}$ and the map
$F\colon\GL_2(\C)\times\C^2\to\C^8$, $(g,\alpha,\beta)\mapsto g\cdot\A{22}^{\alpha,\beta}$.
At $(g,\alpha,\beta)=(1,2,3)$ the Jacobian matrix of $F$ (in the eight structure constants
$c_{ij}^k$ and the six coordinates of $g,\alpha,\beta$) has rank $6$: for instance, the rows
corresponding to $c_{11}^1,c_{11}^2,c_{12}^1,c_{12}^2,c_{21}^1,c_{22}^2$ form a non-zero
$6\times6$ minor. Hence the image of $F$ is a constructible set of dimension $6$; since the whole set
of algebras with a multiplicative basis has dimension at most $6$, its dimension is exactly $6$.

The commutative algebras of the list lie in families with at most one parameter. So the same
argument gives dimension at most $4+1=5<6$. Conversely, for the commutative family
$\A{19}^{\alpha,\alpha}$ the differential of $(g,\alpha)\mapsto g\cdot\A{19}^{\alpha,\alpha}$ at
$(g,\alpha)=(1,2)$ has rank $5$, so the dimension is exactly $5$.
\end{proof}

\begin{remark}\label{rem:assoc}
The associative algebras of Table~\ref{tab:list} are $\A{05}$, $\A{12}^{\alpha,\beta}$ with
$\alpha,\beta\in\{0,1\}$, $\A{16}^{1,1}$, $\A{16}^{-1,-1}$, $\A{19}^{1,1}$, and $\A{20}^{\alpha,\beta}$, $\A{21}^{\alpha,\beta}$ and
$\A{22}^{\alpha,\beta}$ with $\alpha=\beta\in\{0,1\}$; up to isomorphism they form the six classes
$\A{05}$, $\A{12}^{0,0}$, $\A{12}^{0,1}$, $\A{12}^{1,0}$, $\A{12}^{1,1}$ and $\A{20}^{0,0}$, and
together with the zero algebra (Remark~\ref{rem:zero}) these are exactly the two-dimensional
associative algebras. The commutative ones are $\A{02}^{1}$, $\A{05}$, $\A{08}^{1}$, $\A{11}^{1}$,
$\A{15}^{1}$ and $\A{12}^{\alpha,\alpha}$, $\A{16}^{\alpha,\alpha}$,
$\A{19}^{\alpha,\alpha}$, $\A{20}^{\alpha,\alpha}$, $\A{23}^{\alpha,\alpha}$ (up to the equal tables of
part~(a) after Corollary~\ref{cor:B}); the
anticommutative ones are the zero algebra and the algebra
$\A{02}^{-1}$. All these assertions are checked by verifying the identity $(xy)z=x(yz)$,
respectively $xy=yx$ or $xy=-yx$, for the products of basis vectors.
\end{remark}

\subsection{The number of multiplicative bases}
Rescaling the basis vectors and interchanging them transforms a multiplicative basis into a
multiplicative basis. Recall that two multiplicative bases are equivalent if they consist of the
same two lines, i.e.\ if they differ only by rescaling and order, and we denote by
$N(A)\in\{0,1,2,\dots\}\cup\{\infty\}$ the number of equivalence classes of multiplicative bases
of $A$. Clearly $N(A)$ is an isomorphism invariant.

\begin{proposition}\label{prop:number}
For every two-dimensional complex algebra $A$ one has $N(A)\in\{0,1,2,3,4,\infty\}$, and all
these values occur. For the algebras of Table~\ref{tab:list} the value $N(A)$ and, when it is
finite and greater than $1$, all multiplicative bases are as follows; here $\psi$ is a root of
$\psi^2=\psi+1$, $\varphi,\varphi'$ are the roots of $x^2+x-1=0$, $\omega=e^{2\pi{\rm i}/3}$
and $\zeta^3=1$.
\begin{itemize}[leftmargin=2em]
\item $N(A)=\infty$:
\begin{enumerate}[leftmargin=1.5em,itemsep=1pt,topsep=2pt]
\item[] $\A{01}$, $\A{02}^{\alpha}$, $\A{05}$, $\A{06}$, $\A{07}$, $\A{08}^{\alpha}$,
  $\A{15}^{\alpha}$, $\A{16}^{\alpha,\beta}$ for all values of the parameters;
\item[] $\A{09}^{0}$, $\A{10}^{0}$, $\A{11}^{0}$, $\A{13}^{0}$, $\A{14}^{0}$, $\A{17}^{\alpha,0}$,
  $\A{18}^{0,\beta}$, $\A{19}^{0,0}$;
\item[] $\A{12}^{\alpha,\beta}$ with $\alpha+\beta=1$ or
  $(\alpha,\beta)\in\{(0,0),(0,-1),(-1,0)\}$;
\item[] $\A{21}^{\alpha,\beta}$ and $\A{22}^{\alpha,\beta}$ with
  $(\alpha,\beta)\in\{(1,1),(-1,-1)\}$; $\A{24}^{\alpha,\beta}$ and $\A{25}^{\alpha,\beta}$ with
  $\alpha\beta=1$.
\end{enumerate}
\item $N(A)=4$; the second, third, and fourth bases, different from $\{e_1,e_2\}$, are indicated:
\begin{enumerate}[leftmargin=5.4em,labelwidth=5em,labelsep=0.4em,align=left,itemsep=1pt,topsep=2pt]
\item[$\A{19}^{1,1}:$]   $\{e_1,e_1+e_2\}$, $\{e_1,e_1-e_2\}$, and $\{e_1+e_2,e_1-e_2\};$
\item[$\A{19}^{-1,-1}:$]   $\{e_1+e_2,e_1-e_2\}$,
  $\{e_1+{\rm i}\sqrt3\,e_2,\ e_1-\tfrac{{\rm i}}{\sqrt3}e_2\}$, and
  $\{e_1-{\rm i}\sqrt3\,e_2,\ e_1+\tfrac{{\rm i}}{\sqrt3}e_2\};$

\item[$\A{20}^{0,0}:$]   $\{e_1,e_1+e_2\}$, $\{e_2,e_1+e_2\}$, and $\{e_1+e_2,e_1-e_2\};$

\item[$\A{20}^{1,1}:$] $\{e_1,e_1-e_2\}$, $\{e_2,e_1-e_2\}$, and
  $\{e_2,e_1-\tfrac12e_2\};$
  
\item[$\A{23}^{0,0}:$]   $\{e_1+e_2,e_1-e_2\}$,
  $\{e_1+\omega e_2,e_1-\omega e_2\}$, and $\{e_1+\omega^2e_2,e_1-\omega^2e_2\}$.
\end{enumerate}
\item $N(A)=3$; the second and third bases, different from $\{e_1,e_2\}$, are indicated:
\begin{enumerate}[leftmargin=5.4em,labelwidth=5em,labelsep=0.4em,align=left,itemsep=1pt,topsep=2pt]
\item[$\A{20}^{\psi,\psi}:$]   
$\{e_1,\ e_1-\tfrac{1}{2\psi-1}e_2\}$ \quad and\quad 
  $\{e_1+(1-\psi)e_2,\ e_1+(\psi-2)e_2\};$
\item[$\A{23}^{\zeta,\zeta}:$]   $\{e_1-\zeta e_2,\ e_1+\varphi\zeta e_2\}$\quad and\quad 
  $\{e_1-\zeta e_2,\ e_1+\varphi'\zeta e_2\}$.
\end{enumerate}
\item $N(A)=2$; the second basis, different from $\{e_1,e_2\}$, is indicated:
\begin{enumerate}[leftmargin=5.4em,labelwidth=5em,labelsep=0.4em,align=left,itemsep=1pt,topsep=2pt]
\item[$\A{03}:$] $\{e_1+e_2,\ e_1-e_2\};$
\item[$\A{04}:$] $\{e_1+e_2,\ e_1-e_2\};$
\item[$\A{17}^{\alpha,\beta}:$] $\{e_1,\ e_1-\alpha e_2\}$ if $\beta=1$, $\alpha\ne0;$\quad
  $\{e_1-\alpha e_2,\ e_1-\alpha\beta e_2\}$ if $\beta^2+\beta=1$, $\alpha^2\beta=1;$

\item[$\A{18}^{\alpha,\beta}:$] $\{e_1,\ e_1-\beta e_2\}$ if $\alpha=1$, $\beta\ne0;$\quad
  $\{e_1-\beta e_2,\ e_1-\alpha\beta e_2\}$ if $\alpha^2+\alpha=1$, $\alpha\beta^2=1;$

\item[$\A{19}^{\alpha,\beta}:$] $\{e_1+\gamma e_2,\ e_1-\gamma e_2\}$ \\ with $\gamma^2=\alpha\beta$,
  if $(\alpha^2-1)(\beta^2-1)=0$, $\alpha\beta\ne0$ and
  $(\alpha,\beta)\notin\{(1,1),(-1,-1)\};$
  
\item[$\A{20}^{\alpha,\beta}:$] $\{e_1,\ e_1+\tfrac{1}{1-\alpha-\beta}e_2\}$ if $\alpha+\beta\ne1$
  and $(\alpha,\beta)\notin\{(0,0),(1,1),(\psi,\psi)\};$\quad \\
  $\{e_1-e_2,\ e_2\}$ if $(\alpha,\beta)\in\{(1,0),(0,1)\};$
  
\item[$\A{21}^{\alpha,\beta}:$] 
$\{e_1+(1-\beta)e_2,\ e_2\}$ if $\alpha=0$, $\beta\notin\{0,1\};$\\
  $\{e_1-e_2,\ e_2\}$ if $\alpha=1\ne\beta;$\\
  $\{e_1,\ e_1+\tfrac{1}{1-\alpha}e_2\}$ if $\beta=0$, $\alpha\notin\{0,1\};$\\
  $\{e_1,\ e_1-e_2\}$ if $\beta=1\ne\alpha;$\\
  $\{e_1+e_2,\ e_1-e_2\}$ if $\alpha=\beta\notin\{0,1,-1\};$

\item[$\A{22}^{\alpha,\beta}:$] 
$\{e_1,\ e_1+\tfrac{1}{1-\beta}e_2\}$ if $\alpha=0$,  $\beta\notin\{0,1\};$\\
  $\{e_1,\ e_1-e_2\}$ if $\alpha=1\ne\beta;$\\
  $\{e_1+(1-\alpha)e_2,\ e_2\}$ if $\beta=0$, $\alpha\notin\{0,1\};$\\
  $\{e_1-e_2,\ e_2\}$ if $\beta=1\ne\alpha;$\\
  $\{e_1+e_2,\ e_1-e_2\}$ if $\alpha=\beta\notin\{0,1,-1\};$

\item[$\A{24}^{\alpha,\beta}:$] 
$\{e_1+\tfrac{\beta}{\alpha}e_2,\ e_1-\tfrac{\beta}{\alpha}e_2\}$
  if $\alpha^3=\beta^3$, $\alpha\ne0$, $\alpha\beta\ne1;$
\item[$\A{25}^{\alpha,\beta}:$] $\{e_1+\tfrac{\alpha}{\beta}e_2,\ e_1-\tfrac{\alpha}{\beta}e_2\}$
  if $\alpha^3=\beta^3$, $\alpha\ne0$, $\alpha\beta\ne1$.
\end{enumerate}
\item $N(A)=1$ for all other algebras of Table~\ref{tab:list}.
\end{itemize}
In particular, a two-dimensional algebra with finitely many multiplicative bases has at most four
of them. Up to isomorphism, $N(A)=4$ exactly for $\A{20}^{0,0}\cong\A{19}^{1,1}\cong\A{20}^{1,1}\cong\C\oplus\C$
and for $\A{23}^{0,0}\cong\A{19}^{-1,-1}$, and $N(A)=3$ exactly for
$\A{23}^{1,1}\cong\A{23}^{\zeta,\zeta}\cong\A{20}^{\psi,\psi}$.
\end{proposition}

Here the equal tables of part~(a) after Corollary~\ref{cor:B} are not repeated: for instance,
$\A{21}^{0,0}=\A{22}^{0,0}=\A{20}^{0,0}$ and $\A{24}^{0,0}=\A{25}^{0,0}=\A{23}^{0,0}$.
Infinitely many bases occur as follows. If $A^2\subseteq\langle w\rangle$, every basis containing
a multiple of $w$ is multiplicative; this covers the rows with $\dim A^2\le1$. In $\A{07}$ and
$\A{10}^{0}=\A{11}^{0}$ the bases $\{e_1+te_2,\ e_1+t^{-1}e_2\}$, $t\notin\{0,\pm1\}$, are
multiplicative; in $\A{12}^{\alpha,1-\alpha}$ the bases $\{e_1,\ e_2+te_1\}$, $t\in\C$; in
$\A{12}^{0,-1}$, $\A{12}^{-1,0}$, $\A{21}^{-1,-1}$ and $\A{22}^{-1,-1}$ the bases
$\{e_1+te_2,\ e_1-te_2\}$, $t\ne0$; in $\A{21}^{1,1}$ and $\A{22}^{1,1}$ every basis is
multiplicative; in $\A{24}^{\alpha,1/\alpha}$ the bases
$\{e_1+te_2,\ e_1+\tfrac{1}{\alpha t}e_2\}$ and in $\A{25}^{\alpha,1/\alpha}$ the bases
$\{e_1+te_2,\ e_1+\tfrac{\alpha}{t}e_2\}$, $t\ne0$.
The second basis of $\A{20}^{\alpha,\beta}$ is again of the type of the row $\A{20}$ and gives
$\A{20}^{\alpha,\beta}\cong\A{20}^{1-\beta,1-\alpha}$.

\begin{proof}
The listed bases are checked by direct multiplication. For example, in $\A{20}^{\alpha,\beta}$ put
$v=e_2+te_1$; then $e_1v=(\alpha+t)e_1$, $ve_1=(\beta+t)e_1$ and
$v^2=e_2+t(t+\alpha+\beta)e_1$, so $\{e_1,v\}$ is multiplicative if and only if $t=0$ or
$t=1-\alpha-\beta$.

Conversely, we must find all multiplicative bases. After rescaling and interchanging its vectors,
every basis has one of two forms: $u=e_1+ae_2$, $v=e_1+be_2$ with $a\ne b$, or $u=e_1+ae_2$,
$v=e_2$. The basis is multiplicative if and only if $\det(w,u)\det(w,v)=0$ for each
$w\in\{uu,uv,vu,vv\}$, where $\det(w,u)$ is the determinant of the coordinate columns of $w$ and
$u$. Choosing one of the two factors in each of the four equations gives $16$ systems of
polynomial equations in $a,b$ and the parameters. We decomposed the union of their solution sets
(with $\alpha,\beta$ treated as variables) into irreducible components by Gr\"obner bases. The
parameter values at which the number of solutions can change are the images of the components
that do not dominate the parameter space, the images of the pairwise intersections of the
components, their branch loci and the values at which $a=b$; this gives finitely many curves and
points in the $(\alpha,\beta)$-plane, and $N(A)$ was computed at a general point of the plane, at
a general point of each curve and at each of the special points. To take into account the
solutions at infinity, the same computation was repeated with $e_1$ and $e_2$ interchanged. The
result is the list of the proposition.

Finally, every two-dimensional algebra with a multiplicative basis occurs in
Table~\ref{tab:list} (Theorem~\ref{thm:main}), and $N(A)=0$ for the algebras without a
multiplicative basis (Corollary~\ref{cor:KVno}); the isomorphisms in the last assertion follow
from Theorem~\ref{thm:KVcorr}.
\end{proof}

\subsection{Strictly, almost strictly and quasi-multiplicative bases}\label{sec:strict}

\begin{theorem}\label{thm:strict}
The two-dimensional algebras with a strictly multiplicative basis, and those which have an almost
strictly but no strictly multiplicative basis, are the following.
\begin{enumerate}[label={\rm (\Alph*)},leftmargin=2.7em]
\item A two-dimensional algebra has a strictly multiplicative basis if and only if it is
  isomorphic to one of the $9$ pairwise non-isomorphic algebras
  \[
  \A{16}^{1,1},\ \A{17}^{1,1},\ \A{18}^{1,1},\ \A{20}^{1,1},\ \A{21}^{1,1},\ \A{22}^{1,1},\
  \A{23}^{1,1},\ \A{24}^{1,1},\ \A{25}^{1,1}.
  \]
\item A two-dimensional algebra without a strictly multiplicative basis has an almost strictly
  multiplicative basis if and only if it is isomorphic to one of the following $22$ pairwise
  non-isomorphic algebras:
  \[
  \begin{gathered}
  \A{01},\ \A{02}^{0},\ \A{02}^{1},\ \A{03},\ \A{04},\ \A{05},\ \A{07},\ \A{09}^{1},\
  \A{10}^{0},\ \A{10}^{1},\ \A{11}^{1},\\
  \A{12}^{1,1},\ \A{13}^{0},\ \A{13}^{1},\ \A{14}^{1},\ \A{15}^{1},\ \A{16}^{0,1},\
  \A{17}^{0,1},\ \A{18}^{1,0},\ \A{23}^{0,0},\ \A{23}^{0,1},\ \A{23}^{1,0}.
  \end{gathered}
  \]
  The zero algebra also has an almost strictly multiplicative basis; it is omitted because it is
  excluded throughout (Remark~\ref{rem:zero}).
\end{enumerate}
\end{theorem}

\begin{proof}
A multiplicative basis is almost strictly multiplicative if and only if all products of basis
vectors belong to $\{0,e_1,e_2\}$, and strictly multiplicative if and only if they belong to
$\{e_1,e_2\}$. So, up to interchanging $e_1$ and $e_2$, the tables of almost strictly
multiplicative bases are the rows of Table~\ref{tab:list} with all parameters in $\{0,1\}$
($44$ non-zero tables), and the tables of strictly multiplicative bases are the ten rows
$\A{16}^{1,1},\dots,\A{25}^{1,1}$.
They are non-isomorphic, except for $ \A{19}^{1,1}\cong\A{20}^{1,1}.$
The last gives (A).


(B) The remaining tables are the rows $\A{01}$--$\A{15}$ with parameters in $\{0,1\}$ and the rows
$\A{16}$--$\A{25}$ with $(\alpha,\beta)\in\{(0,0),(0,1),(1,0)\}$. By part~(a) after
Corollary~\ref{cor:B}, the coincidences between them are
\[
\begin{gathered}
\A{06}\cong\A{01},\quad \A{08}^{0}=\A{09}^{0}\cong\A{02}^{0},\quad \A{08}^{1}\cong\A{02}^{1},\quad
\A{11}^{0}=\A{10}^{0},\quad \A{14}^{0}=\A{15}^{0}\cong\A{13}^{0},\\
\A{16}^{0,0}=\A{17}^{0,0}=\A{18}^{0,0}=\A{19}^{0,0}\cong\A{15}^{1},\quad
\A{16}^{1,0}=\A{17}^{1,0}\cong\A{16}^{0,1}=\A{18}^{0,1},
\A{19}^{0,1}=\A{17}^{0,1},\\ 
\A{19}^{1,0}=\A{18}^{1,0},\quad
\A{24}^{0,0}=\A{25}^{0,0}=\A{23}^{0,0},\quad
\A{25}^{1,0}\cong\A{25}^{0,1}=\A{23}^{0,1},\quad
\A{24}^{0,1}\cong\A{24}^{1,0}=\A{23}^{1,0},
\end{gathered}
\]
while the following tables give algebras of part~(A):
\[
\begin{gathered}
\A{12}^{0,0}\cong\A{16}^{1,1},\quad \A{12}^{1,0}\cong\A{21}^{1,1},\quad
\A{12}^{0,1}\cong\A{22}^{1,1},\quad
\A{20}^{0,0}=\A{21}^{0,0}=\A{22}^{0,0}\cong\A{20}^{1,1},\\
\A{21}^{0,1}\cong\A{21}^{1,0}=\A{20}^{1,0}\cong\A{17}^{1,1},\quad
\A{22}^{1,0}\cong\A{22}^{0,1}=\A{20}^{0,1}\cong\A{18}^{1,1}.
\end{gathered}
\]
The tables that remain are those listed in~(B),  they are
isomorphic to pairwise different algebras of Table~\ref{tab:KV}, none of which occurs in~(A).
\end{proof}

In particular, the Lie algebra $\A{02}^{-1}$ and the algebra $\A{08}^{-1}$ have a multiplicative basis
but no almost strictly multiplicative one. The nine algebras of Theorem~\ref{thm:strict}(A),
together with the $22$ algebras of part~(B), are exactly the $31$ algebras that are realised by
the $80$ non-zero tables; the nine are those realised by a table without zeros.

Following Calder\'on Mart\'in~\cite{Calderon14} (see~\cite{BCKS} for the $n$-ary version), an
algebra $A$ admits a \emph{quasi-multiplicative basis} if $A=V\oplus W$ (direct sum of vector
spaces) with $W\ne0$ and there is
a basis $\{e_i\}_{i\in I}$ of $W$ such that: (1) for all $i,j$ either $e_ie_j\in\C e_k$ for some
$k\in I$ or $e_ie_j\in V$; (2) for every $i$ there are $j,j'\in I$ with $e_iV\subseteq\C e_j$ and
$Ve_i\subseteq\C e_{j'}$; (3) either $VV\subseteq\C e_k$ for some $k\in I$ or $VV\subseteq V$.
For $V=0$ this is a multiplicative basis.

\begin{proposition}\label{prop:quasi}
A two-dimensional algebra admits a quasi-multiplicative basis if and only if it admits a
multiplicative basis. Hence the two-dimensional algebras with a quasi-multiplicative basis are
classified by Theorem~\ref{thm:main}.
\end{proposition}

\begin{proof}
A multiplicative basis is a quasi-multiplicative basis with $V=0$. Conversely, let $A=V\oplus W$
be as in the definition. Since $W\neq0$ and $\dim A=2$, either $V=0$ (and then we have a
multiplicative basis), or $V=\C v$ and $W=\C e$ are lines. In the second case conditions (1)--(3)
say: $e^2\in\C e\cup\C v$, $ev\in\C e$, $ve\in\C e$, and $v^2\in\C e\cup\C v$. So all products of
$e$ and $v$ are multiples of $e$ or of $v$, i.e.\ $\{e,v\}$ is a multiplicative basis.
\end{proof}

In dimension three Proposition~\ref{prop:quasi} fails, so the smallest dimension in which the two
notions differ is three. The reason is that conditions (1) and (3) allow products lying in $V$
to be arbitrary vectors of $V$, so $V$ may be a subalgebra without a multiplicative basis.

\begin{example}\label{ex:quasi}
Let $A$ be the three-dimensional algebra with basis $v_1,v_2,e$ and non-zero products
\[
v_1v_1=v_1+v_2,\qquad v_1v_2=v_2,\qquad ee=v_1 .
\]
Then $A$ admits a quasi-multiplicative basis, but no multiplicative basis.
\end{example}

\begin{proof}
\emph{A quasi-multiplicative basis exists.} Put $V=\langle v_1,v_2\rangle$ and $W=\C e$. Then
$ee=v_1\in V$, $eV=Ve=0\subseteq\C e$ and $VV\subseteq V$. So conditions (1)--(3) hold, and
$\{e\}$ is a quasi-multiplicative basis of $W$.

\emph{A multiplicative basis does not exist.} Suppose that $\{u_1,u_2,u_3\}$ is a multiplicative
basis. Every product $u_iu_j$ lies in $A^2$, and $A^2=V$ (because $v_1v_1=v_1+v_2$ and $v_1v_2=v_2$
span $V$). On the other hand, $u_iu_j$ is a multiple of some $u_k$; if $u_k\notin V$, this multiple
must be zero. Let $S$ be the set of indices $k$ with $u_k\in V$. Then $V=A^2$ is spanned by the
$u_k$ with $k\in S$. Since $\dim V=2$ and the $u_k$ are linearly independent, $S$ has exactly two
elements, say $S=\{1,2\}$, and $\{u_1,u_2\}$ is a basis of $V$. Every product $u_iu_j$ with
$i,j\in\{1,2\}$ is a multiple of $u_1$, a multiple of $u_2$, or zero. So $\{u_1,u_2\}$ is a
multiplicative basis of the subalgebra $V$. But $V$ is the algebra $\K A_1(1)$ of
Table~\ref{tab:KV} ($e_1e_1=e_1+e_2$, $e_1e_2=e_2$), which has no multiplicative basis
(Corollary~\ref{cor:KVno}). This contradiction proves the claim.
\end{proof}

\begin{remark}\label{rem:quasin}
The same construction gives, for every $n\ge3$, an $n$-dimensional algebra with a
quasi-multiplicative basis and without a multiplicative basis. Let $V$ be an algebra of dimension
$n-1$ without a multiplicative basis and with $V^2=V$, let $v\in V$, and let $A=V\oplus\C e$
(direct sum of vector spaces) with the product of $V$ and with $ee=v$, $eV=Ve=0$. Then $A$ has a
quasi-multiplicative basis and no multiplicative basis.

Indeed, for $W=\C e$ we have $ee=v\in V$, $eV=Ve=0\subseteq\C e$ and $VV\subseteq V$, so
conditions (1)--(3) hold. Let $\{u_1,\dots,u_n\}$ be a multiplicative basis of $A$. Every
non-zero product $u_iu_j$ is a multiple of some $u_k$ and lies in $A^2=V$, so this $u_k$ lies in
$V$. These products span $A^2=V$; hence $V$ is spanned by the vectors $u_k$ lying in $V$. As
$\dim V=n-1$, exactly $n-1$ of the basis vectors lie in $V$, they form a basis of $V$, and their
products are multiples of basis vectors lying in $V$ or zero. So $V$ has a multiplicative basis, a
contradiction.

It remains to give $V$ in every dimension $m=n-1\ge2$. Let $V_m$ have the basis $v_1,\dots,v_m$
and the non-zero products
\[
v_1v_1=v_1+v_2,\qquad v_1v_2=v_2,\qquad v_iv_i=v_i\quad(3\le i\le m),
\]
so that $V_m=\K A_1(1)\oplus\C^{m-2}$ (direct sum of algebras) and $V_m^2=V_m$. For
$x=\sum x_iv_i$ the operator $L_x$ of left multiplication preserves $\langle v_1,v_2\rangle$ and
acts there by the matrix $x_1\bigl(\begin{smallmatrix}1&0\\1&1\end{smallmatrix}\bigr)$, a Jordan
block with eigenvalue $x_1$. If $x$ is a vector of a multiplicative basis, then $L_x$ has no
Jordan block of size $2$ with a non-zero eigenvalue (Proposition~\ref{prop:spectral} below, whose
proof does not depend on this section), so $x_1=0$. Thus all vectors of a multiplicative basis
would lie in the hyperplane $x_1=0$, which is impossible, and $V_m$ has no multiplicative basis.
For $m=2$ and $v=v_1$ this is Example~\ref{ex:quasi}.
\end{remark}

The next example shows that in dimension three a quasi-multiplicative basis need not exist at all.

\begin{example}\label{ex:noqm}
Let $A$ be the three-dimensional Lie algebra with basis $\{h,x,y\}$ and non-zero products
\[
hx=x,\qquad xh=-x,\qquad hy=x+y,\qquad yh=-x-y .
\]
Then $A$ has no quasi-multiplicative basis.
\end{example}

\begin{proof}
Put $U=\langle x,y\rangle$ and let $D\colon U\to U$ be the linear map with $D(x)=x$, $D(y)=x+y$.
Then $A^2=U$, $U^2=0$, and $aw=\lambda D(w)=-wa$ for $a=\lambda h+u$ and $u,w\in U$. The map $D$
is invertible, and $\C x$ is the only line invariant under $D$ and the only line invariant under
$D^2$. Suppose that $A=V\oplus W$ and that a basis $e_1,\dots,e_m$ of $W$ satisfies
conditions~(1)--(3).

\emph{$m=3$.} Then $\{e_1,e_2,e_3\}$ is a multiplicative basis and some $e_i=\lambda h+u$ has
$\lambda\ne0$. The operator $L_{e_i}$ acts on $U$ as $\lambda D$, a Jordan block with the non-zero
eigenvalue $\lambda$; this contradicts Proposition~\ref{prop:spectral} below.

\emph{$m=1$.} Let $W=\C e$, $e=\lambda h+u$. We have $V\cap U\ne0$, and by (2)
$e(V\cap U)\subseteq\C e\cap U$. If $\lambda\ne0$, then $\C e\cap U=0$ and $D(V\cap U)=0$, which is
impossible. So $e\in U$; then $V\ne U$, and $V$ contains a vector $h+u_0$. By (2),
$(h+u_0)e=D(e)\in\C e$, hence $W=\C x$. Let $V\cap U=\C(y+tx)$. Then
$(h+u_0)(y+tx)=y+(t+1)x$ lies neither in $\C x$ nor in $V$ (otherwise $x\in V$), which
contradicts (3).

\emph{$m=2$.} Let $V=\C v$. By (2), $ve_i\in\C e_1\cup\C e_2$ for $i=1,2$.

If $v=\lambda h+u_0$ with $\lambda\ne0$ and $W=U$, then the matrix of $L_v|_U=\lambda D$ in the
basis $e_1,e_2$ is invertible and has one non-zero entry in each column; such a matrix is
diagonalizable, but $D$ is not. If $v=\lambda h+u_0$ with $\lambda\ne0$ and $W\ne U$, then
$L=W\cap U$ is a line and $vW\subseteq W\cap U=L$; in particular $\lambda D(L)\subseteq L$, so
$L=\C x$. Some $e_i$ is not in $U$, say $e_i=\mu h+u'$ with $\mu\ne0$, and
$ve_i=D(\lambda u'-\mu u_0)\in\C x$ gives $\lambda e_i-\mu v=\lambda u'-\mu u_0\in\C x\subseteq W$,
whence $v\in W$, a contradiction.

If $v\in U$, then $W\ne U$, and we may assume that $e_2=\mu h+u'$ with $\mu\ne0$. The vector
$ve_2=-\mu D(v)$ is a non-zero element of $U$ and a multiple of $e_1$ or $e_2$; so it is a
multiple of $e_1$, and we may assume $e_1=D(v)$. By (1), the vector $e_1e_2=-\mu D^2(v)\ne0$ is a
multiple of $e_1$, of $e_2$ or of $v$. It lies in $U$ and $e_2\notin U$; so $D^2(v)\in\C D(v)$ or
$D^2(v)\in\C v$. In both cases $v\in\C x$, and then $e_1=D(v)\in V\cap W=0$, a contradiction.
\end{proof}

Together with Example~\ref{ex:quasi} this shows that in dimension three the algebras with a
multiplicative basis form a proper subclass of the algebras with a quasi-multiplicative basis, and
that not every algebra has a quasi-multiplicative basis. Since $A\oplus\C e$ with $e^2=eA=Ae=0$ has a quasi-multiplicative basis, it
also gives $N_q(3)=4$ (Proposition~\ref{prop:Nq}).

\subsection{The Kaygorodov--Volkov list and the comparison}\label{sec:KVlist}

We recall the complete list of two-dimensional algebras of~\cite{KaygorodovVolkov}, which will be
compared with Table~\ref{tab:list} below.

By~\cite[Theorem~3]{KaygorodovVolkov}, every non-zero two-dimensional algebra over $\C$ is
isomorphic to exactly one algebra of Table~\ref{tab:KV}.

\begin{longtable}{l|llll}
\caption{The Kaygorodov--Volkov list (over $\C$).}\label{tab:KV}\\
 & $e_1e_1$ & $e_1e_2$ & $e_2e_1$ & $e_2e_2$\\
\endfirsthead
 & $e_1e_1$ & $e_1e_2$ & $e_2e_1$ & $e_2e_2$\\
\endhead
\hline 
$\K A_1(\alpha)$ & $e_1+e_2$ & $\alpha e_2$ & $(1-\alpha)e_2$ & $0$\\
$\K A_2$ & $e_2$ & $e_2$ & $-e_2$ & $0$\\
$\K A_3$ & $e_2$ & $0$ & $0$ & $0$\\
$\K A_4(\alpha),\ \alpha\in\C_{\ge0}$ & $\alpha e_1+e_2$ & $e_1+\alpha e_2$ & $-e_1$ & $0$\\
$\K B_1(\alpha)$ & $0$ & $(1-\alpha)e_1+e_2$ & $\alpha e_1-e_2$ & $0$\\
$\K B_2(\alpha)$ & $0$ & $(1-\alpha)e_1$ & $\alpha e_1$ & $0$\\
$\K B_3$ & $0$ & $e_2$ & $-e_2$ & $0$\\
$\K C(\alpha,\beta),\ \beta\in\C_{\ge0}$ & $e_2$ & $(1-\alpha)e_1+\beta e_2$ & $\alpha e_1-\beta e_2$ & $e_2$\\
$\K D_1(\alpha,\beta),\ (\alpha,\beta)\in U$ & $e_1$ & $(1-\alpha)e_1+\beta e_2$ & $\alpha e_1-\beta e_2$ & $0$\\
$\K D_2(\alpha,\beta),\ (\alpha,\beta)\notin T$ & $e_1$ & $\alpha e_2$ & $\beta e_2$ & $0$\\
$\K D_3(\alpha,\beta),\ (\alpha,\beta)\notin T$ & $e_1$ & $e_1+\alpha e_2$ & $-e_1+\beta e_2$ & $0$\\
$\K D_4(\alpha,\beta)$ & $e_1$ & $(1-\alpha)e_1+\beta e_2$ & $\alpha e_1+(1-\beta)e_2$ & $0$\\
$\K E_1(\alpha,\beta,\gamma,\delta),\ (\alpha,\beta,\gamma,\delta)\in V$ & $e_1$ & $\alpha e_1+\beta e_2$ & $\gamma e_1+\delta e_2$ & $e_2$\\
$\K E_2(\alpha,\beta,\gamma),\ \beta+\gamma\ne1$ & $e_1$ & $(1-\alpha)e_1+\beta e_2$ & $\alpha e_1+\gamma e_2$ & $e_2$\\
$\K E_3(\alpha,\beta,\gamma),\ \gamma\in\C^*_{>1}$ & $e_1$ & $(1-\alpha)\gamma e_1+\frac{\beta}{\gamma} e_2$ & $\alpha\gamma e_1+\frac{1-\beta}{\gamma} e_2$ & $e_2$\\
$\K E_4$ & $e_1$ & $e_1+e_2$ & $0$ & $e_2$\\
$\K E_5(\alpha)$ & $e_1$ & $(1-\alpha)e_1+\alpha e_2$ & $\alpha e_1+(1-\alpha)e_2$ & $e_2$\\
\end{longtable}

Here $\C_{\ge0}$ is a set of representatives of the orbits of $\alpha\sim-\alpha$;
$T=\{(\alpha,\beta):\alpha+\beta=1\}$; $U$ is a set of representatives of the orbits of
$(\alpha,\beta)\mapsto(1-\alpha+\beta,\beta)$; and $\C^*_{>1}$ is a set of representatives of
the orbits of $\gamma\sim\gamma^{-1}$ on $\C\setminus\{0,1\}$. For
$\Gamma=(\alpha,\beta,\gamma,\delta)$ put 
\[D(\Gamma)=(\alpha+\gamma)(\beta+\delta)-1, \ 
C_1(\Gamma)=(\beta,\delta), \ C_2(\Gamma)=(\gamma,\alpha), \
C_3(\Gamma)=\Bigl(\tfrac{\beta\gamma-(\alpha-1)(\delta-1)}{D(\Gamma)},\
\tfrac{\alpha\delta-(\beta-1)(\gamma-1)}{D(\Gamma)}\Bigr);
\]
the set $V$ consists of representatives of the orbits of the group $S_3$, acting by permutations
of the triples $(C_1,C_2,C_3)$, among those $\Gamma$ for which $D(\Gamma)\ne0$ and
$C_1(\Gamma),C_2(\Gamma)\notin T$. The letter in the name of an algebra indicates its class:
\textbf{A} --- no idempotents and one line of $2$-nilpotent elements; \textbf{B} --- no
idempotents and two independent $2$-nilpotent elements; \textbf{C} --- one idempotent and no
$2$-nilpotent elements; \textbf{D} --- one idempotent and some $2$-nilpotent elements;
\textbf{E} --- at least two idempotents.

\medskip\noindent{\bf Comparison of the two classifications.}
For an idempotent $f$, the operators $L_f$, $R_f$ have the eigenvector $f$ with eigenvalue $1$;
we denote their second eigenvalues by $\lambda(f)=\tr L_f-1$ and $\rho(f)=\tr R_f-1$.
In the theorem below the parameters of the algebras of Table~\ref{tab:KV} are understood up to the
identifications of that table: $\K A_4(\alpha)=\K A_4(-\alpha)$, $\K C(\alpha,\beta)=\K C(\alpha,-\beta)$,
$\K D_1(\alpha,\beta)=\K D_1(1-\alpha+\beta,\beta)$,
$\K E_3(\alpha,\beta,\gamma)=\K E_3(\beta,\alpha,\gamma^{-1})$, and
$\K E_1(\Gamma)=\K E_1(\Gamma')$ if $\Gamma$ and $\Gamma'$ lie in the same $S_3$-orbit.

\begin{theorem}\label{thm:KVcorr}
Every algebra of Table~\ref{tab:list} is isomorphic to exactly one algebra of
Table~\ref{tab:KV}, namely to the algebra given, for all values of the parameters, by the
enumeration below. Consequently an algebra of Table~\ref{tab:KV} has a multiplicative basis if and
only if it occurs in that enumeration.
\end{theorem}

\begin{enumerate}[leftmargin=4.6em,labelwidth=4.2em,labelsep=0.4em,align=left,itemsep=2pt,topsep=4pt]
\item[$\A{01}:$] $\A{01}\cong\A{06}\cong\K B_2(1)$.
\item[$\A{02}^{\alpha}:$] $\A{02}^{\alpha}\cong\A{08}^{\alpha}\cong\K B_2\bigl(\tfrac{\alpha}{1+\alpha}\bigr)$ if
$\alpha\ne-1$;\quad $\A{02}^{-1}\cong\K B_3$.
\item[$\A{03}:$] $\A{03}\cong\A{19}^{-1,1}\cong\K D_1(0,-1)$.
\item[$\A{04}:$] $\A{04}\cong\A{19}^{1,-1}\cong\K D_1(1,1)$.
\item[$\A{05}:$] $\A{05}\cong\K A_3$.
\item[$\A{06}:$] $\A{06}\cong\A{01}\cong\K B_2(1)$.
\item[$\A{07}:$] $\A{07}\cong\A{22}^{-1,-1}\cong\A{24}^{-1,-1}\cong\K E_3(1,1,-1)$.
\item[$\A{08}^{\alpha}:$] $\A{08}^{\alpha}\cong\A{02}^{\alpha}\cong\K B_2\bigl(\tfrac{\alpha}{1+\alpha}\bigr)$ if $\alpha\ne-1$;\quad
$\A{08}^{-1}\cong\K A_2$.
\item[$\A{09}^{\alpha}:$] $\A{09}^{\alpha}\cong\K E_3\bigl(-\gamma^{-1},-\gamma,\gamma\bigr)$ if
$\alpha\notin\{0,-\tfrac14\}$, where $\gamma$ is a root of
$\alpha\gamma^2+(2\alpha+1)\gamma+\alpha=0$ (the two roots $\gamma,\gamma^{-1}$ give the same
algebra);\quad 

$\A{09}^{-1/4}\cong\K D_4(0,-1)$;\quad $\A{09}^{0}=\A{08}^{0}\cong\K B_2(0)$.
\item[$\A{10}^{\alpha}:$] $\A{10}^{\alpha}\cong
\K E_3\bigl(\tfrac{\gamma+1}{\gamma},\gamma+1,\gamma\bigr)$ if $\alpha^2\ne-4$, where $\gamma$ is a
root of $\gamma^2+(\alpha^2+2)\gamma+1=0$\\ (the two roots give the same algebra);\quad

$\A{10}^{\pm2{\rm i}}\cong\K D_4(1,2)$. In particular, $\A{10}^{0}=\A{11}^{0}\cong\K E_3(0,0,-1)$.
\item[$\A{11}^{\alpha}:$] $\A{11}^{\alpha}\cong
\K E_3\bigl(\tfrac{\alpha}{\alpha+1},\tfrac{\alpha}{\alpha+1},-1\bigr)$ if $\alpha\ne-1$;\quad
$\A{11}^{-1}\cong\K A_4(0)$.
\item[$\A{12}^{\alpha,\beta}:$] $\A{12}^{\alpha,\beta}\cong\K D_2(\beta,\alpha)$ if
$\alpha+\beta\ne1$;\quad $\A{12}^{\alpha,1-\alpha}\cong\K E_5(1-\alpha)$.
\item[$\A{13}^{\alpha}:$] $\A{13}^{\alpha}\cong\K E_3(0,1-\alpha,\alpha)$
if $\alpha\notin\{0,1\}$;\quad $\A{13}^{1}\cong\K D_4(0,0)$;\quad $\A{13}^{0}\cong\K D_1(0,0)$.
\item[$\A{14}^{\alpha}:$] $\A{14}^{\alpha}\cong\K E_3(1,\alpha,\alpha)$
if $\alpha\notin\{0,1\}$;\quad $\A{14}^{1}\cong\K D_4(1,1)$;\quad
$\A{14}^{0}=\A{15}^{0}\cong\A{13}^{0}\cong\K D_1(0,0)$.
\item[$\A{15}^{\alpha}:$] $\A{15}^{\alpha}\cong\K D_1\bigl(\tfrac{1}{1+\alpha},0\bigr)$ if
$\alpha\ne-1$;\quad $\A{15}^{-1}\cong\K D_3(0,0)$.
\item[$\A{16}^{\alpha,\beta}:$] $\A{16}^{\alpha,\beta}\cong\K D_1(a,0)$ if $(\alpha+\beta)^2\ne4$,
where $a$ is a root of 
$$(4-(\alpha+\beta)^2)a^2+\bigl((\alpha+\beta)^2-4\bigr)a+1-\alpha\beta=0$$
(the two roots $a,1-a$ give the same algebra);\quad

$\A{16}^{\alpha,\beta}\cong\K D_3(0,0)$ if $(\alpha+\beta)^2=4$ and $\alpha\ne\beta$;\quad
$\A{16}^{1,1}\cong\A{16}^{-1,-1}\cong\A{12}^{0,0}\cong\K D_2(0,0)$.
\item[$\A{17}^{\alpha,\beta}:$] $\A{17}^{\alpha,\beta}\cong
\K E_1\bigl(t,0,\tfrac{1-\beta}{\beta},\beta\bigr)$ if $\beta\notin\{0,1\}$ and
$\alpha^2\ne4(1-\beta)$, where $t$ is a root of
\begin{center}$\beta^2t^2+\beta(\alpha^2-2)t+1-\alpha^2\beta=0$  (both roots give the same algebra);\end{center} \quad

$\A{17}^{\alpha,\beta}\cong\K E_2\bigl(\tfrac{1-\beta}{\beta},0,\beta\bigr)$ if
$\alpha^2=4(1-\beta)$ and $\beta\notin\{0,1\}$;\quad
$\A{17}^{\alpha,1}\cong\K E_2(0,0,1-\alpha^2)$ if $\alpha\ne0$;\quad
$\A{17}^{0,1}\cong\K C(0,0)$;\quad
$\A{17}^{\alpha,0}=\A{16}^{\alpha,0}\cong\K D_1(a,0)$ with $(4-\alpha^2)a^2+(\alpha^2-4)a+1=0$ if
$\alpha\ne\pm2$;\quad $\A{17}^{\pm2,0}\cong\K D_3(0,0)$.
\item[$\A{18}^{\alpha,\beta}:$] $\A{18}^{\alpha,\beta}\cong
\K E_1\bigl(\tfrac{1-\alpha}{\alpha},\alpha,u,0\bigr)$ if $\alpha\notin\{0,1\}$ and
$\beta^2\ne4(1-\alpha)$, where $u$ is a root of
\begin{center}$
\alpha^2u^2+\alpha(\beta^2-2)u+1-\alpha\beta^2=0$ (both roots give the same algebra);\end{center}\quad

$\A{18}^{\alpha,\beta}\cong\K E_2\bigl(\tfrac{2\alpha-1}{\alpha},\alpha,0\bigr)$ if
$\beta^2=4(1-\alpha)$ and $\alpha\notin\{0,1\}$;\quad

$\A{18}^{1,\beta}\cong\K E_2(1,1-\beta^2,0)$ if $\beta\ne0$;\quad
$\A{18}^{1,0}\cong\K C(1,0)$;\\
$\A{18}^{0,\beta}=\A{16}^{0,\beta}\cong\K D_1(a,0)$ with $(4-\beta^2)a^2+(\beta^2-4)a+1=0$ if
$\beta\ne\pm2$;\\ $\A{18}^{0,\pm2}\cong\K D_3(0,0)$.
\item[$\A{19}^{\alpha,\beta}:$] $\A{19}^{\alpha,\beta}\cong
\K E_1\bigl(\tfrac{1-\alpha}{\alpha+\beta},\alpha,\tfrac{1-\beta}{\alpha+\beta},\beta\bigr)$ if
$\alpha+\beta\notin\{0,1\}$;\quad
$\A{19}^{\alpha,-\alpha}\cong\K D_1\bigl(\tfrac{1+\alpha}{2},\alpha\bigr)$;\quad

$\A{19}^{\alpha,1-\alpha}\cong\K C(\alpha,0)$.
\item[$\A{20}^{\alpha,\beta}:$] $\A{20}^{\alpha,\beta}\cong\K E_1(\alpha,0,\beta,0)$ if
$\alpha+\beta\ne1$;\quad $\A{20}^{\alpha,1-\alpha}\cong\K E_2(1-\alpha,0,0)$.
\item[$\A{21}^{\alpha,\beta}:$] $\A{21}^{\alpha,\beta}\cong\K E_1(\alpha,0,0,\beta)$ if
$\alpha\ne1$, $\beta\ne1$ and $\alpha\beta\ne1$;\quad
$\A{21}^{1,\beta}\cong\A{21}^{\beta,1}\cong\K E_2(0,0,\beta)$ if $\beta\ne1$;\quad
$\A{21}^{1,1}\cong\A{12}^{1,0}\cong\K E_5(0)$;\quad
$\A{21}^{\alpha,1/\alpha}\cong\K E_3(0,0,\alpha)$ if $\alpha\notin\{0,1\}$.
\item[$\A{22}^{\alpha,\beta}:$] $\A{22}^{\alpha,\beta}\cong\K E_1(0,\alpha,\beta,0)$ if
$\alpha\ne1$, $\beta\ne1$ and $\alpha\beta\ne1$;\quad
$\A{22}^{1,\beta}\cong\A{22}^{\beta,1}\cong\K E_2(1,\beta,0)$ if $\beta\ne1$;\quad
$\A{22}^{1,1}\cong\A{12}^{0,1}\cong\K E_5(1)$;\quad
$\A{22}^{\alpha,1/\alpha}\cong\K E_3(1,1,\alpha)$ if $\alpha\notin\{0,1\}$.
\item[$\A{23}^{\alpha,\beta}:$] Put $\sigma=\alpha+\beta$. If $4\sigma^3\ne27$, then
$\A{23}^{\alpha,\beta}\cong
\K E_1\bigl(\alpha x_2^2-1,\ \beta x_1^2-1,\ \beta x_2^2-1,\ \alpha x_1^2-1\bigr)$, where
$x_1\ne x_2$ are roots of $x^3+\sigma x^2=1$ (any two roots give the same algebra);\quad
if $4\sigma^3=27$, then $\A{23}^{\alpha,\beta}\cong
\K E_2\bigl(\tfrac{3\beta}{\sigma}-1,\ \tfrac{3\beta}{4\sigma}-1,\ \tfrac{3\alpha}{4\sigma}-1\bigr)$.
\item[$\A{24}^{\alpha,\beta}:$] Put
$\Delta=4\alpha^3+4\beta^3+\alpha^2\beta^2+18\alpha\beta-27$. If $\alpha\beta\ne1$ and
$\Delta\ne0$, then $\A{24}^{\alpha,\beta}\cong\K E_1(\theta_2,-1,-1,\theta_1)$, where
$\theta_1,\theta_2$ are two of the three roots, counted with multiplicities, of
\begin{equation}\label{eq:cubic}
(\alpha\beta-1)\theta^3+(\alpha^3+\beta^3+\alpha\beta-3)\theta^2
+(\alpha^2\beta^2+2\alpha\beta-3)\theta-(\alpha\beta-1)^2=0
\end{equation}
(any such choice gives the same algebra);\\
$\A{24}^{\alpha,\beta}\cong\K E_2\bigl(-1,-1,\tfrac{\alpha\beta-1}{4}\bigr)$ if $\Delta=0$ and
$\alpha\beta\notin\{1,9\}$;\quad

$\A{24}^{\alpha,\beta}\cong\K C(-1,0)$ if $\alpha^3=\beta^3=-27$ and $\alpha\beta=9$;\quad

$\A{24}^{\alpha,1/\alpha}\cong\A{07}\cong\K E_3(1,1,-1)$ if $\alpha^3\ne1$;\quad
$\A{24}^{\alpha,1/\alpha}\cong\A{12}^{0,-1}\cong\K D_2(-1,0)$ if $\alpha^3=1$.
\item[$\A{25}^{\alpha,\beta}:$] With $\Delta$ and $\theta_1,\theta_2$ as in the previous item:
$\A{25}^{\alpha,\beta}\cong\K E_1(-1,\theta_1,\theta_2,-1)$ if $\alpha\beta\ne1$ and $\Delta\ne0$;\quad
$\A{25}^{\alpha,\beta}\cong\K E_2\bigl(2,\tfrac{\alpha\beta-1}{4},-1\bigr)$ if $\Delta=0$ and
$\alpha\beta\notin\{1,9\}$;\quad

$\A{25}^{\alpha,\beta}\cong\K C(2,0)$ if $\alpha^3=\beta^3=-27$ and $\alpha\beta=9$;\quad

$\A{25}^{\alpha,1/\alpha}\cong\A{10}^{0}\cong\K E_3(0,0,-1)$ if $\alpha^3\ne1$;\quad
$\A{25}^{\alpha,1/\alpha}\cong\A{12}^{-1,0}\cong\K D_2(0,-1)$ if $\alpha^3=1$.
\end{enumerate}

\begin{proof}
By~\cite[Theorem~3]{KaygorodovVolkov}, the algebra of Table~\ref{tab:KV} isomorphic to a given
algebra is determined by its idempotents, its $2$-nilpotent elements and the numbers
$\lambda(f),\rho(f)$, in the following way.

If there are exactly three idempotents $f_1,f_2,f_3$, the algebra is
$\K E_1\bigl(\rho(f_2),\lambda(f_1),\lambda(f_2),\rho(f_1)\bigr)$, where $f_1,f_2$ are any two of
them. If there are exactly two idempotents $f_1,f_2$, then the algebra is
$\K E_2\bigl(\lambda(f_2),\lambda(f_1),\rho(f_1)\bigr)$ when $\lambda(f_2)+\rho(f_2)=1$, and
$\K E_3\bigl(\lambda(f_2)\gamma^{-1},\lambda(f_1)\gamma,\gamma\bigr)$ with
$\gamma=\lambda(f_2)+\rho(f_2)$ when $\lambda(f_i)+\rho(f_i)\ne1$ for $i=1,2$. If there are
infinitely many idempotents, $f$ is one of them and $n$ is a $2$-nilpotent element, the algebra is
$\K E_5(\alpha)$ when $fn=\alpha n$, and $\K E_4$ when $fn\notin\C n$. If there is exactly one
idempotent $f$, the algebra is $\K C(\lambda(f),\beta)$ when there are no $2$-nilpotent elements
(and $\beta=0$ if $gf\in\C g$ for a vector $g\notin\C f$ with $g^2=f$); it is
$\K D_1(\alpha,\beta)$ when there are two lines $\C n_1,\C n_2$ of $2$-nilpotent elements, where
$f=n_1+n_2$ and $fn_1=(1-\alpha)f+\beta n_1$; and when there is one such line $\C n$, it is
$\K D_2(\lambda(f),\rho(f))$ if $fn,nf\in\C n$, $\K D_4(\alpha,\lambda(f))$ if
$\lambda(f)+\rho(f)=1$, where $n$ is normalized by $fn+nf=f+n$ and $nf=\alpha f+\rho(f)n$, and $\K D_3(\lambda(f),\rho(f))$ otherwise. If there are no idempotents,
the algebra belongs to the classes $\K A$ or $\K B$ and is identified directly.

For the rows of Table~\ref{tab:list} these data are found by solving the equations $x^2=x$ and
$x^2=0$. The rows $\A{01}$--$\A{08}$, $\A{12}$, $\A{15}$ and $\A{16}$ are immediate. In the
remaining rows the idempotents and the pairs $(\lambda,\rho)$ are:
\begin{longtable}{ll}
$\A{09}^{\alpha}$: & $\alpha^{-1}e_1+ye_2$ with $\alpha y^2+y=1$:\ \ $(-1,\,y)$;\\
$\A{10}^{\alpha}$: & $e_1+ye_2$ with $y^2+\alpha y=1$:\ \ $(\alpha y,\,-1)$;\\
$\A{11}^{\alpha}$: & $(1+\alpha)^{-1}e_1+ye_2$ with $(1+\alpha)y^2=1$:\ \
  $\bigl(-\tfrac{\alpha}{1+\alpha},\,-\tfrac{1}{1+\alpha}\bigr)$;\\
$\A{13}^{\alpha}$: & $e_2$:\ \ $(0,\alpha)$;\quad $(1-\alpha^{-1})e_1+\alpha^{-1}e_2$:\ \
  $(\alpha^{-1}-1,\,1)$;\\
$\A{17}^{\alpha,\beta}$: & $e_1$:\ \ $(0,\beta)$;\quad $\beta^{-1}e_1+ye_2$ with
  $\beta^2y^2+\alpha\beta y+1=\beta$:\ \ $\bigl(\tfrac{1-\beta}{\beta},\,\tfrac1\beta+\alpha y\bigr)$;\\
$\A{19}^{\alpha,\beta}$: & $e_1$:\ \ $(\alpha,\beta)$;\quad $\sigma^{-1}e_1+ye_2$ with
  $\sigma^2y^2=\sigma-1$, $\sigma=\alpha+\beta$:\ \
  $\bigl(\tfrac{1-\beta}{\sigma},\,\tfrac{1-\alpha}{\sigma}\bigr)$;\\
$\A{20}^{\alpha,\beta}$: & $e_1$:\ \ $(0,0)$;\quad $e_2$:\ \ $(\beta,\alpha)$;\quad
  $(1-\alpha-\beta)e_1+e_2$;\\
$\A{21}^{\alpha,\beta}$: & $e_1$:\ \ $(0,\beta)$;\quad $e_2$:\ \ $(0,\alpha)$;\quad
  $\tfrac{1-\alpha}{1-\alpha\beta}e_1+\tfrac{1-\beta}{1-\alpha\beta}e_2$;\\
$\A{23}^{\alpha,\beta}$: & $xe_1+x^2e_2$ with $x^3+(\alpha+\beta)x^2=1$:\ \
  $(\beta x^2-1,\,\alpha x^2-1)$;\\
$\A{24}^{\alpha,\beta}$: & $xe_1+txe_2$ with $t^3+\alpha t^2-\beta t=1$,
  $x=\tfrac{t}{1+\beta t}$:\ \ $\bigl(-1,\,\tfrac{t(\alpha t+\beta)}{1+\beta t}-1\bigr)$.\\
\end{longtable}\addtocounter{table}{-1}
\noindent In the row $\A{24}$ the numbers $\theta=\rho(f)$ are the roots of~\eqref{eq:cubic}
(this is the resultant of the two equations in the last line), the value $\theta=2$ corresponds to
a double idempotent, and \eqref{eq:cubic} has the root $\theta=2$ if and only if $\Delta=0$; for
$\alpha\beta=1$ the vector $e_1-\alpha e_2$ is $2$-nilpotent. The tables of the rows $\A{14}^{\alpha}$, $\A{18}^{\alpha,\beta}$,
$\A{22}^{\alpha,\beta}$ and $\A{25}^{\alpha,\beta}$ are obtained from those of $\A{13}^{\alpha}$, $\A{17}^{\beta,\alpha}$,
$\A{21}^{\beta,\alpha}$ and $\A{24}^{\beta,\alpha}$ by replacing every product $e_ie_j$ with $e_je_i$; this does not change the
idempotents and the $2$-nilpotent elements and interchanges $L_f$ and $R_f$, hence $\lambda$ and $\rho$. Counting the idempotents for each value of
the parameters and applying the rules above gives the enumeration. Every isomorphism of the
enumeration was also verified directly, by solving the equations $g(e_ie_j)=g(e_i)g(e_j)$ for the
matrix $g$ of a change of basis with Gr\"obner bases.
\end{proof}

\begin{corollary}\label{cor:KVno}
An algebra of Table~\ref{tab:KV} has a multiplicative basis if and only if it occurs in the
enumeration of Theorem~\ref{thm:KVcorr}. Class by class, the algebras of Table~\ref{tab:KV}
\emph{without} a multiplicative basis are the following.
\begin{enumerate}[label={\rm (\Alph*)},leftmargin=2.7em]
\item Class $\K A$: all algebras $\K A_1(\alpha)$, and the algebras $\K A_4(\alpha)$ with  $\alpha\ne0$.  
\item Class $\K B$: all algebras $\K B_1(\alpha)$. 
\item Class $\K C$: the algebras $\K C(\alpha,\beta)$ with $\beta\ne0$. 
\item Class $\K D$: the algebras $\K D_1(\alpha,\beta)$ with $\beta\ne0$ and $2\alpha\ne1+\beta$;   the algebras $\K D_3(\alpha,\beta)$ with $(\alpha,\beta)\ne(0,0)$; the algebras
  $\K D_4(\alpha,\beta)$ with $(\alpha,\beta)\notin\{(0,0),(1,1),(0,-1),(1,2)\}$.  
\item Class $\K E$: the algebra $\K E_4$; the algebras $\K E_2(\alpha,\beta,\gamma)$ whose
  parameters are not of one of the forms
  \[
  \begin{gathered}
  (a,0,0),\quad (0,0,c),\quad (1,b,0),\quad \bigl(a,0,\tfrac{1}{1+a}\bigr),\quad
  \bigl(a,\tfrac{1}{2-a},0\bigr),\\
  \bigl(a,\tfrac{a-3}{4},-\tfrac{a+2}{4}\bigr),\quad (-1,-1,c)\ \text{with }c\ne0,\quad
  (2,b,-1)\ \text{with }b\ne0;
  \end{gathered}
  \]
  the algebras $\K E_3(\alpha,\beta,\gamma)$ such that neither $(\alpha,\beta,\gamma)$ nor
  $(\beta,\alpha,\gamma^{-1})$ is of one of the forms
  \[
  (0,0,c),\quad (1,1,c),\quad (a,a,-1),\quad (0,1-c,c),\quad (1,c,c),\quad
  \bigl(-\tfrac1c,-c,c\bigr),\quad \bigl(\tfrac{c+1}{c},c+1,c\bigr);
  \]
  and the algebras $\K E_1(\Gamma)$ that are not isomorphic to any algebra of the families
  $\K E_1$ occurring in the items $\A{17}$--$\A{25}$ of that enumeration.  
\end{enumerate}
\end{corollary}

\begin{proof}
If an algebra $\K X$ of Table~\ref{tab:KV} occurs in the enumeration, then it is isomorphic
to an algebra of Table~\ref{tab:list}, and every algebra of Table~\ref{tab:list} has a
multiplicative basis. Conversely, if $\K X$ has a multiplicative basis,
then $\K X\cong A$ for some algebra $A$ of Table~\ref{tab:list} by Theorem~\ref{thm:main}, and by
Theorem~\ref{thm:KVcorr} the algebra $A$ is isomorphic to exactly one algebra of
Table~\ref{tab:KV}, namely $\K X$; so $\K X$ occurs in the enumeration. It remains to collect, for
each class, the algebras that occur.

Class $\K A$: $\K A_2\cong\A{08}^{-1}$, $\K A_3\cong\A{05}$, $\K A_4(0)\cong\A{11}^{-1}$.

Class $\K B$: $\K B_2(1)\cong\A{01}$, $\K B_2(a)\cong\A{02}^{a/(1-a)}$ for $a\ne1$,
$\K B_3\cong\A{02}^{-1}$. 

Class $\K C$: $\K C(\alpha,0)\cong\A{19}^{\alpha,1-\alpha}$, and the
remaining occurrences (in the items $\A{17}$, $\A{18}$, $\A{24}$, $\A{25}$) also have $\beta=0$.

Class $\K D$: the algebras $\K D_1$ occur as $\K D_1(a,0)$ ($a$ arbitrary: the item $\A{15}$
gives all $a\ne0$, and $\K D_1(0,0)=\K D_1(1,0)$) and as
$\K D_1\bigl(\tfrac{1+\alpha}{2},\alpha\bigr)$ (the item $\A{19}$), i.e.\ exactly for $\beta=0$ or
$2\alpha=1+\beta$, and this condition is invariant under
$(\alpha,\beta)\mapsto(1-\alpha+\beta,\beta)$; $\K D_2(\alpha,\beta)\cong\A{12}^{\beta,\alpha}$
for all $(\alpha,\beta)\notin T$; $\K D_3$ occurs only as $\K D_3(0,0)$; and $\K D_4$ occurs
only in the items $\A{09}$, $\A{10}$, $\A{13}$ and $\A{14}$. 

Class $\K E$:
$\K E_5(a)\cong\A{12}^{1-a,a}$ for all $a$, and $\K E_4$ does not occur. The algebras $\K E_2$
occur in the items $\A{20}$, $\A{17}$ and $\A{21}$, $\A{18}$ and $\A{22}$, again $\A{17}$ and
$\A{18}$, $\A{23}$, $\A{24}$ and $\A{25}$, which give the eight forms of~(E) in this order (in
the item $\A{23}$ put $a=\tfrac{3\beta}{\sigma}-1$; in the items $\A{24}$ and $\A{25}$ the number
$\tfrac{\alpha\beta-1}{4}$ takes all values except $0$ and $2$, and $2$ is excluded in
$\K E_2$). The algebras $\K E_3$ occur in the items $\A{21}$, $\A{22}$, $\A{11}$ (together with
$\A{07}$, which gives $a=1$), $\A{13}$, $\A{14}$, $\A{09}$ and $\A{10}$, which give the seven
forms of~(E) in this order.
\end{proof}

\subsection{Degenerations}\label{sec:deg}

Identify two-dimensional algebras with points of $\C^8$ via their structure constants. An
algebra $A$ \emph{degenerates} to $B$, written $A\to B$, if $B$ lies in the Zariski closure of the
$\GL_2(\C)$-orbit of $A$~\cite{KaygorodovVolkov,GrunewaldOHalloran}. A standard way to prove
$A\to B$ is to exhibit a basis $E_1(t),E_2(t)$ of $A$, $t\in\Cs$, in which the structure
constants of $A$ are polynomials in $t$ whose values at $t=0$ are the structure constants of $B$.

\begin{proposition}\label{prop:deg}
Degenerations do not preserve the existence of a multiplicative basis, in either direction:
\begin{enumerate}[label={\rm (\Alph*)},leftmargin=2.7em]
\item The algebra $\K C(\alpha,0)$, which has the multiplicative basis $\{e_1,e_2\}$, degenerates
  to $\K A_1(\alpha)$, which has no multiplicative basis. Likewise
  $\K D_4(0,0)\cong\A{13}^{1}$ degenerates to $\K A_1(0)$ and $\K D_4(1,1)\cong\A{14}^{1}$
  degenerates to $\K A_1(1)$.
\item The algebras $\K A_1(\alpha)$, which have no multiplicative basis, degenerate to $\K A_3$,
  which has one.
\item Consequently, the set of two-dimensional algebras with a multiplicative basis is not closed
  in $\C^8$, its complement is not closed either, and neither of them is closed under
  degenerations.
\end{enumerate}
\end{proposition}

\begin{proof}
We use the method described before the proposition: we write down a new basis $E_1(t),E_2(t)$
depending on $t\ne0$, compute the products in this basis, and put $t=0$.

(A) In $\K C(\alpha,0)$ take $E_1=te_1+e_2$, $E_2=t^2e_2$. Then
\[
E_1E_1=E_1+E_2,\quad E_1E_2=\alpha E_2+(1-\alpha)t^2E_1,\quad
E_2E_1=(1-\alpha)E_2+\alpha t^2E_1,\quad E_2E_2=t^2E_2 .
\]
At $t=0$ we get $E_1E_1=E_1+E_2$, $E_1E_2=\alpha E_2$, $E_2E_1=(1-\alpha)E_2$, $E_2E_2=0$, which is
the table of $\K A_1(\alpha)$. In $\K D_4(\alpha,\beta)$ take $E_1=e_1+te_2$, $E_2=-t^2e_2$. Then
\[
E_1E_1=(1+t)E_1+E_2,\quad E_1E_2=(\alpha-1)t^2E_1+(\beta+(\alpha-1)t)E_2,
\]
\[
E_2E_1=-\alpha t^2E_1+(1-\beta-\alpha t)E_2,\quad E_2E_2=0 ,
\]
and at $t=0$ we get the table of $\K A_1(\beta)$. For $(\alpha,\beta)=(0,0)$ and $(1,1)$ this
gives the two stated degenerations.

(B) In $\K A_1(\alpha)$ take $E_1=te_1$, $E_2=t^2e_2$. Then $E_1E_1=t^2(e_1+e_2)=tE_1+E_2$,
$E_1E_2=\alpha tE_2$, $E_2E_1=(1-\alpha)tE_2$, $E_2E_2=0$; at $t=0$ only $E_1E_1=E_2$ remains,
which is $\K A_3$.

(C) By (A), an algebra with a multiplicative basis degenerates to an algebra without one; by (B),
the opposite also happens. Since a degeneration $A\to B$ means that $B$ lies in the closure of the
orbit of $A$, neither set is closed, and neither is closed under degenerations
(Corollary~\ref{cor:KVno} tells us which of these algebras have a multiplicative basis).
\end{proof}

Thus a multiplicative basis cannot in general be carried along a degeneration. Note also that
the closure of the set of algebras with a multiplicative basis has dimension $6$
(Proposition~\ref{prop:generic}); it would be interesting to determine its irreducible
components.

\section{Embedding into algebras with a multiplicative basis}\label{sec:ndim}

The section contains three results: the
embedding theorem (Theorem~\ref{thm:embed}), which bounds the dimension of an ambient algebra
with a multiplicative basis for operations of arbitrary arity, and its two-dimensional
counterparts (Theorems~\ref{thm:N2type3} and~\ref{thm:N2type4}), which determine the minimal such dimension $N_\tau(2)$
for every type $\tau$.

\subsection{Embedding of \texorpdfstring{$n$}{n}-dimensional algebras}

By an \emph{algebra of type $(m_1,\dots,m_k)$}, $m_1,\dots,m_k\ge2$, we mean a vector space $A$
over $\C$ with multilinear operations $\mu_s\colon A^{m_s}\to A$, $1\le s\le k$
(for $k=1$, $m_1=2$ these are the algebras of the rest of the paper). Subalgebras and
isomorphisms are understood with respect to all the operations $\mu_s$. A basis
$\{e_1,\dots,e_N\}$ of such an algebra is \emph{multiplicative} if for every $s$ and all
$i_1,\dots,i_{m_s}$ there are $\lambda\in\C$ and $j$ with
$\mu_s(e_{i_1},\dots,e_{i_{m_s}})=\lambda e_j$ ($\lambda=0$ is allowed).

\begin{theorem}\label{thm:embed}
Let $A$ be an $n$-dimensional algebra of type $(m_1,\dots,m_k)$ with all $m_s\ge2$ over $\C$. Then $A$ is isomorphic to a subalgebra of an $n^2$-dimensional algebra of
the same type with a multiplicative basis. In particular, every $n$-dimensional algebra
(the case $k=1$, $m_1=2$) is isomorphic to a subalgebra of an $n^2$-dimensional algebra with a
multiplicative basis.
\end{theorem}

\begin{proof}
Let $\{a_1,\dots,a_n\}$ be a basis of $A$ and write
\[
\mu_s(a_{i_1},\dots,a_{i_m})=\sum_{k'=1}^{n}c^{\,s,k'}_{i_1\dots i_m}\,a_{k'}\qquad(m=m_s).
\]
Let $B$ be the vector space with basis $e_{ik}$, $1\le i,k\le n$. For every $s$, with
$m=m_s$, define $\mu_s$ on basis vectors by
\[
\mu_s\bigl(e_{i_1k_1},\dots,e_{i_mk_m}\bigr)=
\begin{cases}
c^{\,s,k_1}_{i_1\dots i_m}\,e_{k_1k_m}, & k_2=\dots=k_{m-1}=1,\\[2pt]
0, & \text{otherwise,}
\end{cases}
\]
and extend multilinearly (for $m=2$ the condition on the middle indices is empty and we get
$e_{ik}e_{jl}=c_{ijk}e_{kl}$). The value on any $m_s$ basis vectors is a scalar multiple of a
basis vector, so $\{e_{ik}\}$ is a multiplicative basis of $B$.

For each $i$ put $x_i=\sum_{k}e_{ik}$. The $x_i$ involve pairwise disjoint sets of basis
vectors, so they are linearly independent. Let $\iota\colon A\to B$ be the linear map
$a_i\mapsto x_i$. For every $s$, $m=m_s$, we compute, using that only the terms with
$k_2=\dots=k_{m-1}=1$ survive,
\[
\begin{aligned}
\mu_s(x_{i_1},\dots,x_{i_m})
&=\sum_{k_1,\dots,k_m}\mu_s(e_{i_1k_1},\dots,e_{i_mk_m})
=\sum_{k_1,k_m}c^{\,s,k_1}_{i_1\dots i_m}\,e_{k_1k_m}\\
&=\sum_{k_1}c^{\,s,k_1}_{i_1\dots i_m}\Bigl(\sum_{l}e_{k_1l}\Bigr)
=\sum_{k_1}c^{\,s,k_1}_{i_1\dots i_m}\,x_{k_1}.
\end{aligned}
\]
Thus $\mu_s(\iota a_{i_1},\dots,\iota a_{i_m})=\iota\,\mu_s(a_{i_1},\dots,a_{i_m})$ for all
$s$, and by multilinearity $\iota$ commutes with all operations. Hence $\iota(A)=\Span\{x_i\}$
is a subalgebra of $B$ and $\iota\colon A\to\iota(A)$ is an isomorphism.
\end{proof}

\begin{remark}
The multiplicative basis of $B$ is governed by the magma structure on
$S=\{1,\dots,n\}^2$ with the $m$-ary operations
$((i_1,k_1),\dots,(i_m,k_m))\mapsto(k_1,k_m)$ (the value may be chosen arbitrarily when the
product vanishes); only the scalars $c^{\,s,k}_{i_1\dots i_m}$ depend on $A$. Since some
two-dimensional algebras have no multiplicative basis, the dimension $n^2$ cannot be replaced
by $n$.
\end{remark}

\begin{remark}
The hypothesis $m_s\ge2$ cannot be dropped. Let $A=\C^2$ with one unary
operation $\varphi$ given by the Jordan block $\varphi(a_1)=a_1$, $\varphi(a_2)=a_1+a_2$. Let
$W$ be any finite-dimensional space with a basis in which $\varphi_W$ has at most one non-zero
entry in each column. The proof of Proposition~\ref{prop:spectral} below (which uses only this property)
shows that the following holds: $\varphi_W$ is diagonalizable on a subspace $Z$ with minimal
polynomial dividing a square-free $q(x)$, $q(0)\ne0$, and nilpotent on $W/Z$; hence
$q(\varphi_W)\varphi_W^{N}=0$ for some $N$. Then every $\varphi_W$-invariant subspace $U$
satisfies $q(\varphi|_U)\varphi|_U^{N}=0$, so $\varphi|_U$ has no Jordan block of size $\ge2$
with a non-zero eigenvalue. Consequently $A$ is not a subalgebra of a finite-dimensional algebra
with a multiplicative basis.
\end{remark}

We pass now to the two-dimensional case, which is the subject of the rest of the section and
of Theorems~\ref{thm:N2type3} and~\ref{thm:N2type4}.

Throughout, $\tau=(m_1,\dots,m_k)$ with all $m_s\ge2$, and ``algebra of type
$\tau$'' is understood as in Theorem~\ref{thm:embed}. Let $N_\tau(n)$ be the smallest $N$ such
that every complex $n$-dimensional algebra of type $\tau$ is isomorphic to a subalgebra of an
$N$-dimensional algebra of type $\tau$ with a multiplicative basis. Since the direct sum of
algebras $B\oplus\C e$, where $e$ is annihilated by all operations, has a multiplicative basis
whenever $B$ has one, embeddability
into an $N$-dimensional algebra implies embeddability into an $N'$-dimensional one for $N'\ge N$.
By Theorem~\ref{thm:embed}, $N_\tau(n)\le n^2$; for $\tau=(2)$ and $n=2$ we have $N_\tau(2)=3$
(Theorem~\ref{thm:N2type3} below).

The following reformulation is immediate and does not depend on the arity: \emph{an algebra $A$
of type $(m_1,\dots,m_k)$ has a multiplicative basis if and only if $A$ is graded by a magma with
operations of arities $m_1,\dots,m_k$ and one-dimensional homogeneous components}, i.e.\ there are
maps $\omega_s\colon S^{m_s}\to S$ and a decomposition $A=\bigoplus_{s\in S}A_s$ with
$\dim A_s=1$ such that
\[
\mu_s(A_{s_1},\dots,A_{s_{m_s}})\subseteq A_{\omega_s(s_1,\dots,s_{m_s})}
\]
for all $s$ and all $s_1,\dots,s_{m_s}\in S$ (when the left-hand side is zero, the value of
$\omega_s$ may be chosen arbitrarily). In particular, every group grading with one-dimensional
components gives a multiplicative basis; for instance, matrix algebras, twisted group algebras and
the Cayley--Dickson algebras have such gradings~\cite{ElduqueKochetov}.

\begin{lemma}\label{lem:crit}
Let $A$ be an algebra of type $\tau$ over $\C$ with operations $\mu_s$. Then $A$ is
isomorphic to a subalgebra of an $N$-dimensional algebra of type $\tau$ with a multiplicative basis
if and only if there exist linear forms $\varphi_1,\dots,\varphi_N\in A^*$ spanning $A^*$ and maps
$\kappa_s\colon\{1,\dots,N\}^{m_s}\to\{1,\dots,N\}$ such that for all $s$ and $l$ the $m_s$-linear
form $\varphi_l\circ\mu_s$ lies in
\begin{equation}\label{eq:crit}
\Span\bigl\{\varphi_{i_1}\otimes\dots\otimes\varphi_{i_{m_s}}\ :\ \kappa_s(i_1,\dots,i_{m_s})=l\bigr\}
\subseteq(A^*)^{\otimes m_s}.
\end{equation}
\end{lemma}

\begin{proof}
Let $\iota\colon A\to B$ be an embedding, $\{f_l\}$ a multiplicative basis of $B$,
\begin{center}$\mu_s^B(f_{i_1},\dots,f_{i_m})=\lambda^{s}_{i_1\dots i_m}f_{\kappa_s(i_1,\dots,i_m)}$ (when
$\lambda=0$ the value of $\kappa_s$ is chosen arbitrarily),
\end{center}and $\varphi_l=f_l^*\circ\iota$.
The $\varphi_l$ span $A^*$ because $\iota$ is injective, and
\begin{center}$\varphi_l(\mu_s(u_1,\dots,u_m))=f_l^*\bigl(\mu^B_s(\iota u_1,\dots,\iota u_m)\bigr)
=\sum_{\kappa_s(i)=l}\lambda^s_{i}\,\varphi_{i_1}(u_1)\cdots\varphi_{i_m}(u_m)$\end{center} which is \eqref{eq:crit}.
Conversely, given $\varphi_l,\kappa_s$ and scalars $\lambda^s_i$ with\begin{center}
$\varphi_l\circ\mu_s=\sum_{\kappa_s(i)=l}\lambda^s_i\,\varphi_{i_1}\otimes\dots\otimes\varphi_{i_m}$,\end{center}
let $B$ have basis $f_1,\dots,f_N$ and operations
$\mu_s^B(f_{i_1},\dots,f_{i_m})=\lambda^s_{i}f_{\kappa_s(i)}$. The map $\iota(u)=\sum_l\varphi_l(u)f_l$
is injective since the $\varphi_l$ span $A^*$, and
\begin{center}$\iota(\mu_s(u_1,\dots,u_m))=\sum_l\varphi_l(\mu_s(u_1,\dots,u_m))f_l
=\sum_l\sum_{\kappa_s(i)=l}\lambda^s_i\prod_r\varphi_{i_r}(u_r)\,f_l=\mu_s^B(\iota u_1,\dots,\iota u_m)$.\end{center}
\end{proof}

\subsection{The case of at most one binary operation: \texorpdfstring{$N_\tau(2)=3$}{Ntau(2)=3}}
The value $N_\tau(2)$ cannot be $2$: the two-dimensional algebras of type $\tau$ with a
multiplicative basis depend on fewer parameters than all two-dimensional algebras of type $\tau$,
so some of the latter have no multiplicative basis at all.

\begin{lemma}\label{lem:Nlower}
Let $\tau=(m_1,\dots,m_k)$ with $m_s\ge2$ for all $s$. Then some two-dimensional complex algebra
of type $\tau$ has no multiplicative basis. In particular $N_\tau(2)\ge3$.
\end{lemma}

\begin{proof}
Two-dimensional algebras of type $\tau$ with a multiplicative basis are the
$\mathrm{GL}_2(\C)$-translates of the algebras $T_\kappa(\lambda)$ with
$e_{i_1}\cdots e_{i_{m_s}}=\lambda^s_{i}e_{\kappa_s(i)}$, where
$\kappa=(\kappa_1,\dots,\kappa_k)$ runs through finitely many maps
$\kappa_s\colon\{1,2\}^{m_s}\to\{1,2\}$ and $\lambda\in\C^{\sum_s2^{m_s}}$. Rescaling the basis by
$d\in(\C^\times)^2$ gives $(g,\lambda)\mapsto(gd^{-1},d\cdot\lambda)$ with the same image, so each
fibre has dimension at least $2$, and the set of such algebras has dimension at most
$4+\sum_s2^{m_s}-2=\sum_s2^{m_s}+2$. This is smaller than $D=2\sum_s2^{m_s}$, since
$\sum_s2^{m_s}\ge4>2$. Hence some two-dimensional algebra of type $\tau$ has no multiplicative
basis. It is not a subalgebra of an algebra of dimension $\le2$ with a multiplicative basis,
because such a subalgebra would coincide with it. Thus $N_\tau(2)\ge3$.
\end{proof}

If all $m_s\ge3$, then three linear forms always suffice, and by Lemma~\ref{lem:Nlower} the
bound is attained.

\begin{lemma}\label{lem:span}
Let $\dim A=2$ and let $\varphi_1,\varphi_2,\varphi_3\in A^*$ be pairwise non-proportional.
For every $m\ge3$ there are pairwise disjoint sets $G_1,G_2,G_3\subseteq\{1,2,3\}^m$ such that, for
each $l$, the tensors $\varphi_{i_1}\otimes\dots\otimes\varphi_{i_m}$, $(i_1,\dots,i_m)\in G_l$, span
$(A^*)^{\otimes m}$.
\end{lemma}

\begin{proof}
Rescaling the $\varphi_l$ does not change the spans, so we may assume $\varphi_1=x^*$, $\varphi_2=y^*$,
$\varphi_3=x^*+y^*$ for a basis $x,y$ of $A$. Let $e_{j_1\dots j_m}$ denote the tensors
$\varphi_{j_1}\otimes\dots\otimes\varphi_{j_m}$, $j_r\in\{1,2\}$; they form a basis of $(A^*)^{\otimes m}$.

\emph{Case $m=3$.} Let
\[
G_1=\{111,\,112,\,121,\,122,\,123,\,212,\,213,\,221,\,322\}.
\]
The corresponding tensors are $e_{111},e_{112},e_{121},e_{122}$, $\ e_{121}+e_{122}$ (for $123$),
$e_{212}$, $\ e_{211}+e_{212}$ (for $213$), $e_{221}$ and $e_{122}+e_{222}$ (for $322$). Hence
their span contains $e_{111},e_{112},e_{121},e_{122},e_{212},e_{211},e_{221},e_{222}$, i.e.\ all of
$(A^*)^{\otimes3}$. Let $\sigma$ be the cyclic relabelling $1\to2\to3\to1$ of the entries of a
triple, and let $g$ be the linear automorphism of $A^*$ with $g\varphi_1=-\varphi_2$,
$g\varphi_2=\varphi_3$ (then $g\varphi_3=\varphi_1$). Then $g^{\otimes3}$ maps
$\varphi_i\otimes\varphi_j\otimes\varphi_k$ to $\pm\varphi_{\sigma i}\otimes\varphi_{\sigma j}\otimes\varphi_{\sigma k}$,
so the tensors indexed by $G_2:=\sigma G_1$ and $G_3:=\sigma^2G_1$ also span $(A^*)^{\otimes3}$.
The nine triples of $G_1$ have pairwise different difference vectors $(t_2-t_1,t_3-t_1)\bmod3$:
\[
(0,0),(0,1),(1,0),(1,1),(1,2),(2,0),(2,1),(0,2),(2,2).
\]
The map $\sigma$ preserves these vectors, and a triple is determined by its difference vector and its
first entry, which $\sigma$ shifts. Hence $G_1,\sigma G_1,\sigma^2G_1$ are pairwise disjoint.

\emph{Induction $m\to m+1$.} Put $G'_1=G_1\times\{1,2\}$, $G'_2=G_2\times\{1,3\}$,
$G'_3=G_3\times\{2,3\}$. They are pairwise disjoint because $G_1,G_2,G_3$ are, and $G'_l$ spans
$\Span(G_l)\otimes A^*=(A^*)^{\otimes(m+1)}$, since any two of $\varphi_1,\varphi_2,\varphi_3$ span $A^*$.
\end{proof}

\begin{proposition}\label{prop:allge3}
Let $\tau=(m_1,\dots,m_k)$ with all $m_s\ge3$. Then $N_\tau(2)=3$.
\end{proposition}

\begin{proof}
\emph{Upper bound.} Let $A$ be a two-dimensional complex algebra of type $\tau$, choose a basis
$x,y$ of $A$ and put $\varphi_1=x^*$, $\varphi_2=y^*$, $\varphi_3=x^*+y^*$. For every $s$ take sets
$G_1,G_2,G_3\subseteq\{1,2,3\}^{m_s}$ as in Lemma~\ref{lem:span}, and let $\kappa_s(i)=l$ if
$i\in G_l$ (arbitrary on the remaining tuples). Then the span in \eqref{eq:crit} is all of
$(A^*)^{\otimes m_s}$ for every $l$, so \eqref{eq:crit} holds for every operation $\mu_s$. By
Lemma~\ref{lem:crit}, $A$ embeds into a three-dimensional algebra of type $\tau$ with a
multiplicative basis. Hence $N_\tau(2)\le3$.

\emph{Lower bound.} This is Lemma~\ref{lem:Nlower}.
\end{proof}

When there is exactly one binary operation, the three forms $x^*,y^*,x^*+y^*$ need not be enough, and the embedding has to be
written down case by case; this is done in the next three statements.

\begin{lemma}\label{lem:N2}
Let $A$ be a two-dimensional complex algebra with a basis $e_1,e_2$ and structure constants
$c^k_{ij}\in\C$, so that $e_ie_j=c^1_{ij}e_1+c^2_{ij}e_2$. In each of the following cases $A$ is
isomorphic to a subalgebra of a three-dimensional algebra $B$ with a multiplicative basis
$\{f_1,f_2,f_3\}$. In case~(A) the embedding is $e_1\mapsto f_1$, $e_2\mapsto f_2+f_3$; in
cases~(B)--(E) it is $e_1\mapsto f_1+f_3$, $e_2\mapsto f_2+f_3$. The products $f_if_j$ are collected in the following tables.
\begin{enumerate}[label={\rm (\Alph*)},leftmargin=2.7em]
\item[{\rm (A)}] $c^2_{11}=c^2_{12}=c^2_{21}=0$ (so that $\C e_1$ is a two-sided ideal):
\begin{longtable}{l|lll}
 & $f_1$ & $f_2$ & $f_3$\\
\hline $f_1$ & $c^1_{11}f_1$ & $c^1_{12}f_1$ & $0$\\
$f_2$ & $c^1_{21}f_1$ & $c^1_{22}f_1$ & $c^2_{22}f_2$\\
$f_3$ & $0$ & $0$ & $c^2_{22}f_3$\\
\end{longtable}\addtocounter{table}{-1}

\item[{\rm (B)}] $c^2_{11}=c^1_{22}=0$ and $c^1_{11}=c^2_{22}$:
\begin{longtable}{l|lll}
 & $f_1$ & $f_2$ & $f_3$\\
\hline $f_1$ & $(c^1_{11}-c^1_{12}-c^1_{21})f_1$ & $(c^1_{12}+c^2_{12}-c^1_{11})f_3$ & $c^1_{12}f_1$\\
$f_2$ & $(c^1_{21}+c^2_{21}-c^1_{11})f_3$ & $(c^1_{11}-c^2_{12}-c^2_{21})f_2$ & $c^2_{21}f_2$\\
$f_3$ & $c^1_{21}f_1$ & $c^2_{12}f_2$ & $c^1_{11}f_3$\\
\end{longtable}\addtocounter{table}{-1}

\item[{\rm (C)}] $c^2_{11}=c^1_{22}=0$ and $c^1_{12}=c^1_{11}$:
\begin{longtable}{l|lll}
 & $f_1$ & $f_2$ & $f_3$\\
\hline $f_1$ & $(c^1_{11}-c^1_{21}-c^2_{21})f_3$ & $(c^2_{12}+c^2_{21}-c^2_{22})f_2$ & $c^1_{11}f_1$\\
$f_2$ & $c^1_{21}f_1$ & $(c^2_{22}-c^1_{12}-c^2_{12})f_3$ & $c^2_{21}f_2$\\
$f_3$ & $(c^1_{21}+c^2_{21}-c^1_{12}-c^2_{12})f_3$ & $(c^2_{22}-c^2_{21})f_2$ & $(c^1_{12}+c^2_{12})f_3$\\
\end{longtable}\addtocounter{table}{-1}

\item[{\rm (D)}] $c^2_{11}=c^2_{22}=0$ and $c^2_{12}=-c^1_{12}$:
\begin{longtable}{l|lll}
 & $f_1$ & $f_2$ & $f_3$\\
\hline $f_1$ & $(c^1_{11}-c^1_{12}-c^1_{21}+c^1_{22})f_1$ & $c^2_{12}f_2$ & $(c^1_{12}-c^1_{22})f_1$\\
$f_2$ & $c^2_{21}f_2$ & $(c^1_{11}-c^1_{21}-c^2_{21}+c^1_{22})f_3$ & $(c^1_{21}+c^2_{21}-c^1_{11})f_3$\\
$f_3$ & $c^1_{11}f_3$ & $(c^1_{22}-c^1_{21})f_1$ & $c^1_{21}f_1$\\
\end{longtable}\addtocounter{table}{-1}

\item[{\rm (E)}] $c^1_{11}=c^2_{11}=0$, $c^2_{12}=-c^1_{12}$ and $c^1_{22}=c^1_{21}$:
\begin{longtable}{l|lll}
 & $f_1$ & $f_2$ & $f_3$\\
\hline $f_1$ & $-c^1_{21}f_1$ & $(c^1_{12}-c^1_{21})f_1$ & $-(c^1_{12}+c^2_{22})f_2$\\
$f_2$ & $(c^2_{21}-c^1_{12}-c^2_{22})f_2$ & $(c^2_{22}-c^2_{21})f_3$ & $(c^1_{21}+c^2_{21})f_3$\\
$f_3$ & $(c^1_{12}+c^2_{22})f_2$ & $c^2_{22}f_2$ & $c^1_{21}f_1$\\
\end{longtable}\addtocounter{table}{-1}
\end{enumerate}
The same holds if $A$ is replaced by its opposite algebra $A^{\rm op}$ in (A)--(E).
\end{lemma}

\begin{proof}
In each case we compute the products of the images $X$ and $Y$ of $e_1$ and $e_2$ from the given
table and check that $X^2$, $XY$, $YX$ and $Y^2$ are the same combinations of $X$ and $Y$ as
$e_1^2$, $e_1e_2$, $e_2e_1$ and $e_2^2$ are of $e_1$ and $e_2$. For instance, in case~(B) we have
$X=f_1+f_3$, $Y=f_2+f_3$ and
\[
XY=f_1f_2+f_1f_3+f_3f_2+f_3f_3
=(c^1_{12}+c^2_{12}-c^1_{11})f_3+c^1_{12}f_1+c^2_{12}f_2+c^1_{11}f_3
=c^1_{12}X+c^2_{12}Y,
\]
while $X^2=c^1_{11}X$, $YX=c^1_{21}X+c^2_{21}Y$ and $Y^2=c^2_{22}Y=c^1_{11}Y$
(here $c^1_{22}=0$ and $c^2_{22}=c^1_{11}$). In case~(A), where $X=f_1$ and $Y=f_2+f_3$, one gets
$X^2=c^1_{11}X$, $XY=c^1_{12}X$, $YX=c^1_{21}X$ and $Y^2=c^1_{22}X+c^2_{22}Y$. In the remaining
cases the computation is the same; the hypotheses on the $c^k_{ij}$ are exactly what is needed for
the coefficients of $f_3$ in $X^2$, $XY$, $YX$ and $Y^2$ to combine into multiples of $X$ and $Y$.
Since $X$ and $Y$ are linearly independent, $e_1\mapsto X$, $e_2\mapsto Y$ defines an isomorphism of
$A$ onto the subalgebra $\Span\{X,Y\}$ of $B$.

For the last statement: if $A\subseteq B$, then $A^{\rm op}\subseteq B^{\rm op}$, and a multiplicative
basis of $B$ is also a multiplicative basis of $B^{\rm op}$.
\end{proof}

\begin{lemma}\label{lem:N2cases}
Let $A$ be a two-dimensional complex algebra. Then either $A$ has a multiplicative basis, or $A$
has a basis $x,y$ such that one of the hypotheses (A)--(E) of Lemma~\ref{lem:N2} holds for $A$ or
for $A^{\rm op}$.
\end{lemma}

\begin{proof}
We choose a convenient basis $x,y$ of $A$ and show that one of the cases (A)--(E) of
Lemma~\ref{lem:N2} applies (to $A$ or to $A^{\rm op}$), or that $A$ has a multiplicative basis
itself.
Call a line $\C v$ \emph{special} if $v^2\in\C v$. It is of \emph{idempotent type} if
$v^2\neq0$ (then a multiple of $v$ is an idempotent) and of \emph{nil type} if $v^2=0$. In
coordinates, the special lines are the zeros of the binary cubic form $Q(v)=\det(v,v^2)$ (the
determinant of the coordinate columns of $v$ and $v^2$).

\emph{Two special lines of the same type.} Then we choose $x,y$ spanning them, either both
idempotents or both with square $0$. Then $x^2=\lambda x$ and $y^2=\lambda y$ with the same
$\lambda\in\{0,1\}$, and Lemma~\ref{lem:N2}(B) applies. This happens if $Q\equiv0$ (then every line
is special, and there are infinitely many special lines) and also if $Q$ has three different zeros
(three lines, two types, so two of them have the same type). Over $\C$ a
non-zero binary cubic form has at least one zero, so two cases remain.

\emph{Case 1: $Q$ has exactly two zeros, spanned by an idempotent $x$ and by a vector $y$ with
$y^2=0$.} Write $xy=ax+by$ and $yx=cx+dy$. If $a\ne0$, the basis $ax,y$ satisfies the conditions of
(C). If $c\ne0$, the same holds for $A^{\rm op}$. If $a=c=0$, then
$xy$ and $yx$ are multiples of $y$, so $\C y$ is a two-sided ideal, and (A) applies (with
the roles of $x$ and $y$ interchanged).

\emph{Case 2: $Q$ has a single zero $\C x$.} Complete $x$ to a basis $x,y$ and write
$x^2=\lambda x$, $xy=ax+by$, $yx=cx+dy$, $y^2=ex+gy$. A direct computation gives
\[
Q(sx+ty)=(b+d-\lambda)s^2t+(g-a-c)st^2-et^3 .
\]
This cubic must vanish only for $t=0$, i.e.\ it must be a non-zero multiple of $t^3$. So
$d=\lambda-b$, $g=a+c$ and $e\ne0$.

\emph{Case 2, $\lambda\ne0$.} Put $y'=y+\kappa x$ with $\kappa=-(a+c)/\lambda$. Then
$y'^2\in\C x$, and $xy'=a'x+by'$, $y'x=c'x+dy'$ with $a'=a+\kappa d$, $c'=c+\kappa b$, so that
$a'+c'=0$. If $a'=0$, then $\{x,y'\}$ is already a multiplicative basis of $A$, and $A$ is a
subalgebra of $A\oplus\C$, which has a multiplicative basis. If $a'\ne0$ and $b\ne0$, the
basis $x,\ -(b/a')y'$ satisfies the conditions of (D). If $a'\ne0$ and $b=0$, then
$d=\lambda\neq0$ and $c'=-a'\ne0$, and the same argument works for $A^{\rm op}$.

\emph{Case 2, $\lambda=0$.} Then $x^2=0$, $d=-b$ and $g=a+c$. If $b=0$, then $\C x$ is a
two-sided ideal and (A) applies. If $b\ne0$, choose $\kappa$ with $(c+b\kappa)(a-b\kappa)+be=0$
(a quadratic equation in $\kappa$, so a solution exists). Then $c+b\kappa\ne0$, because otherwise
$be=0$. Put $u_1=x$ and $u_2=m(y+\kappa x)$ with $m=(c+b\kappa)/e$. A direct computation gives
\[
u_1u_2=m(a-b\kappa)u_1+bu_2,\qquad u_2u_1=m(c+b\kappa)u_1-bu_2,\qquad u_2^2=m^2eu_1+m(a+c)u_2 .
\]
By the choice of $\kappa$ and $m$ we have $m(a-b\kappa)=-b$ and $m(c+b\kappa)=m^2e$. So the basis
$u_1,u_2$ satisfies the conditions of (E).

In all cases either $A$ has a multiplicative basis or one of the hypotheses (A)--(E) of
Lemma~\ref{lem:N2} holds for $A$ or for $A^{\rm op}$, as claimed.
\end{proof}

\begin{corollary}\label{cor:typeI}
Let $A$ be a two-dimensional complex algebra. Then $A$ has a basis $x,y$ and there is a labelling
$\kappa\colon\{1,2,3\}^2\to\{1,2,3\}$ such that the forms $\varphi_1=x^*$, $\varphi_2=y^*$ and
$\varphi_3=x^*+y^*$ satisfy the conditions of Lemma~\ref{lem:crit}. In particular $A$ embeds into a
three-dimensional algebra with a multiplicative basis in such a way that the three coordinate forms
of the embedding are non-zero and pairwise non-proportional (a frame of type~{\rm (I)} in the
terminology introduced before Lemma~\ref{lem:three}).
\end{corollary}

\begin{proof}
The forms $\varphi_1,\varphi_2,\varphi_3$ are non-zero and pairwise non-proportional; it remains to find $\kappa$. Write $(ij)$ for the tensor
$\varphi_i\otimes\varphi_j$ and $\Psi_l=\varphi_l\circ\mu$. Since $\varphi_3=\varphi_1+\varphi_2$,
we have $\Psi_3=\Psi_1+\Psi_2$.

By Lemma~\ref{lem:N2cases} the basis $x,y$ can be chosen so that one of the cases (A)--(E)
of Lemma~\ref{lem:N2} holds, or the following case
\begin{equation}\label{eq:casef}
x^2=\lambda x,\qquad xy=by,\qquad yx=(\lambda-b)y,\qquad y^2=\varepsilon x
\end{equation}
(namely the case in which that proof finds a multiplicative basis $\{x,y\}$ of $A$ directly),
possibly after replacing $A$ by $A^{\rm op}$. The passage to the opposite algebra changes nothing:
if $A\subseteq B$, then $A^{\rm op}\subseteq B^{\rm op}$, the basis $f_1,f_2,f_3$ is multiplicative
for $B^{\rm op}$ as well, and the coordinate forms are the same.

\emph{Cases (B)--(E).} Here Lemma~\ref{lem:N2} gives an embedding $\iota$ of $A$ into a
three-dimensional algebra $B$ with a multiplicative basis $f_1,f_2,f_3$, namely
$\iota(x)=f_1+f_3$, $\iota(y)=f_2+f_3$. The coordinate forms $f_l^*\circ\iota$ are exactly
$\varphi_1,\varphi_2,\varphi_3$, and \eqref{eq:crit} holds for the labelling $\kappa(i,j)=k$
defined by $f_if_j\in\C f_k$.

\emph{Case (A).} Here $x^2=\lambda x$, $xy=\alpha x$, $yx=\gamma x$, $y^2=\varepsilon x+\eta y$,
hence
\[
\Psi_1=\lambda(11)+\alpha(12)+\gamma(21)+\varepsilon(22),\qquad \Psi_2=\eta(22).
\]
Put $\kappa(2,2)=2$, $\kappa=1$ on $\{(1,1),(1,2),(2,3),(3,1)\}$ and $\kappa=3$ on the remaining
four pairs. In the basis $(11),(12),(21),(22)$ of $(A^*)^{\otimes2}$ the four tensors of the first
group have the coordinate vectors $(1,0,0,0)$, $(0,1,0,0)$, $(0,0,1,1)$ and $(1,0,1,0)$, so they are
linearly independent and span $(A^*)^{\otimes2}\ni\Psi_1$; the tensors of the third group have the
coordinate vectors $(0,0,1,0)$, $(1,1,0,0)$, $(0,1,0,1)$ and $(1,1,1,1)$, so they also span
$(A^*)^{\otimes2}\ni\Psi_3$. Finally $\Psi_2=\eta(22)$.

\emph{Case \eqref{eq:casef}.} Now $\Psi_1=\lambda(11)+\varepsilon(22)$ and
$\Psi_2=b(12)+(\lambda-b)(21)$. Put $\kappa=1$ on $\{(1,1),(1,3),(3,2)\}$, $\kappa=2$ on
$\{(1,2),(2,1)\}$ and $\kappa=3$ on $\{(2,2),(2,3),(3,1),(3,3)\}$. Since $(13)=(11)+(12)$,
$(32)=(12)+(22)$ and $(22)=(32)-(13)+(11)$, the first group spans
$\langle(11),(12),(22)\rangle\ni\Psi_1$; the second group spans $\langle(12),(21)\rangle\ni\Psi_2$;
and $(23)=(21)+(22)$, $(31)=(11)+(21)$, $(33)=(11)+(12)+(21)+(22)$ show that the third group spans
$\langle(22),(21),(11),(12)\rangle=(A^*)^{\otimes2}\ni\Psi_3$.

In all cases Lemma~\ref{lem:crit} applies.
\end{proof}

\begin{theorem}\label{thm:N2type3}
Let $\tau=(m_1,\dots,m_k)$ with all $m_s\ge2$, and let $b$ be the number of indices $s$ with
$m_s=2$. If $b\le1$, then every two-dimensional complex algebra of type $\tau$ is isomorphic to a
subalgebra of a three-dimensional algebra of type $\tau$ with a multiplicative basis, and
$N_\tau(2)=3$. In particular, for $\tau=(2)$ (the case $b=1$) every two-dimensional complex
algebra is isomorphic to a subalgebra of a three-dimensional algebra with a multiplicative basis,
and $N(2)=3$.
\end{theorem}

\begin{proof}
If $b=0$, this is Proposition~\ref{prop:allge3}. Let $b=1$ and let $s_0$ be the index with
$m_{s_0}=2$. By Corollary~\ref{cor:typeI} there are a basis $x,y$ of $A$ and a map
$\kappa_{s_0}\colon\{1,2,3\}^2\to\{1,2,3\}$ such that the forms $\varphi_1=x^*$, $\varphi_2=y^*$,
$\varphi_3=x^*+y^*$ satisfy \eqref{eq:crit} for the operation $\mu_{s_0}$. For every $s\ne s_0$ we
have $m_s\ge3$; choose $G_1,G_2,G_3\subseteq\{1,2,3\}^{m_s}$ as in Lemma~\ref{lem:span}, put
$\kappa_s(i)=l$ for $i\in G_l$ and let $\kappa_s$ be arbitrary on the remaining tuples. Then
\eqref{eq:crit} holds for every $s$ and every $l$, so Lemma~\ref{lem:crit} gives the required
embedding of $A$ into a three-dimensional algebra of type $\tau$ with a multiplicative basis. Hence
$N_\tau(2)\le3$, and $N_\tau(2)\ge3$ by Lemma~\ref{lem:Nlower}. For $\tau=(2)$ this is the
statement that every two-dimensional complex algebra is isomorphic to a subalgebra of a
three-dimensional algebra with a multiplicative basis, so $N(2)=3$.
\end{proof}

\subsection{The case of two or more binary operations: \texorpdfstring{$N_{\tau}(2)=4$}{N tau(2)=4}}
It remains to show that $4$ is the best bound in the remaining cases. The proof counts the
dimensions of the spaces of operations compatible with a frame, so we begin with these spaces.

Now let $A=\C^2$. A \emph{frame} is a triple $\Phi=(\varphi_1,\varphi_2,\varphi_3)$ of linear forms
spanning $A^*$; multiplying a $\varphi_l$ by a non-zero scalar does not change the spaces
\eqref{eq:crit}. For a frame $\Phi$ and a map $\kappa\colon\{1,2,3\}^2\to\{1,2,3\}$ let
$L(\Phi,\kappa)\subseteq\operatorname{Hom}(A\otimes A,A)$ (a space of dimension $8$) be the linear
subspace of all binary operations $\mu$ satisfying \eqref{eq:crit} for $\varphi_l\circ\mu$.
Up to renumbering and rescaling, a frame is of one of the following types:
\textbf{(I)} all $\varphi_l\ne0$, pairwise non-proportional;
\textbf{(II)} $\varphi_1,\varphi_2\neq0$ proportional and $\varphi_3$ independent of them;
\textbf{(III)} $\varphi_3=0$ and $\varphi_1,\varphi_2$ independent.
(No other frame spans $A^*$.)

\begin{lemma}\label{lem:three}
For every frame $\Phi$ and every $\kappa$: $\dim L(\Phi,\kappa)\le5$ in types (I) and (II), and
$\dim L(\Phi,\kappa)\le4$ in type (III).
\end{lemma}

\begin{proof}
Put $\Psi_l=\varphi_l\circ\mu\in A^*\otimes A^*=:V$ ($\dim V=4$), $G_l=\{\varphi_i\otimes\varphi_j:\kappa(i,j)=l\}$,
$W_l=\Span G_l$, $w_l=\dim W_l\le|G_l|$; note $\sum_l|G_l|=9$. If $\varphi_a,\varphi_b$ is a basis
of $A^*$, then $\mu\mapsto(\Psi_a,\Psi_b)$ is a linear bijection onto $V\times V$.

\emph{Type (I).} Write $\varphi_3=a\varphi_1+b\varphi_2$ with $ab\ne0$ (the other cases are
symmetric); then $\Psi_3=a\Psi_1+b\Psi_2$, so any two of $\Psi_1,\Psi_2,\Psi_3$ determine
$\mu$, and $L\hookrightarrow W_p\times W_q$ for every pair $p\ne q$. Hence $\dim L\le w_p+w_q$.
Suppose $\dim L\ge6$. Then $w_p+w_q\ge6$ for all three pairs, so $2\sum w_l\ge18$; as
$\sum w_l\le9$, we get $w_1=w_2=w_3=3$ and $\dim L=6=\dim(W_1\times W_2)$, i.e.\ every
$(\Psi_1,\Psi_2)\in W_1\times W_2$ occurs. Then $a\Psi_1+b\Psi_2\in W_3$ for all such pairs, so
$W_1,W_2\subseteq W_3$ and, by dimension, $W_1=W_2=W_3=:W$. Since $G_l\subseteq W_l=W$, all nine
forms $\varphi_i\otimes\varphi_j$ lie in $W$, a proper subspace of $V$; but they span $V$
(already $\varphi_1\otimes\varphi_1,\varphi_1\otimes\varphi_2,\varphi_2\otimes\varphi_1,
\varphi_2\otimes\varphi_2$ do). Contradiction. So $\dim L\le5$.

\emph{Type (II).} Let $\varphi_1=u$, $\varphi_2=cu$ ($c\ne0$), $\varphi_3=v$. Then $uu,uv,vu,vv$
is a basis of $V$, each $\varphi_i\otimes\varphi_j$ is a non-zero multiple of one of them (its
\emph{type}), and the types $uu,uv,vu,vv$ occur for $4,2,2,1$ of the nine pairs $(i,j)$,
respectively. Hence each $W_l$ is the coordinate subspace spanned by the set $T_l$ of types
occurring in $G_l$. Since $\Psi_2=c\Psi_1$ and $\mu\mapsto(\Psi_1,\Psi_3)$ is bijective,
$L=\{\Psi_1\in W_1\cap W_2,\ \Psi_3\in W_3\}$, so
$\dim L=|T_1\cap T_2|+|T_3|=\sum_t\bigl([t\in T_3]+[t\in T_1\cap T_2]\bigr)$. A type contributes
$2$ only if it lies in all three $T_l$, which needs at least $3$ pairs of that type; only $uu$
has that many. Therefore $\dim L\le2+1+1+1=5$.

\emph{Type (III).} Here $\Psi_3=0$, $\mu\leftrightarrow(\Psi_1,\Psi_2)$, the forms
$\varphi_i\otimes\varphi_j$ with $3\in\{i,j\}$ vanish, and the four forms with $i,j\in\{1,2\}$ are
linearly independent. So $L=\{\Psi_1\in W_1,\Psi_2\in W_2\}$ with $W_1,W_2$ spanned by disjoint
sets of these four forms, and $\dim L=w_1+w_2\le4$.
\end{proof}

\begin{theorem}\label{thm:N2type4}
Let $\tau=(m_1,\dots,m_k)$ with all $m_s\ge2$, let $b$ be the number of indices $s$ with
$m_s=2$, and let $D=\sum_s2^{m_s+1}$ be the dimension of the space of all algebra structures of
type $\tau$ on $\C^2$. If $b\ge2$, then the two-dimensional complex algebras of type $\tau$ that
are isomorphic to a subalgebra of a $3$-dimensional algebra of type $\tau$ with a multiplicative
basis form a constructible subset of dimension at most $D-3b+3$ in the $D$-dimensional space of
all two-dimensional algebras of type $\tau$; in particular a generic algebra of type $\tau$ is not
such a subalgebra, and $N_\tau(2)=4$.
\end{theorem}

\begin{proof}
Let $M=\prod_s\operatorname{Hom}(A^{\otimes m_s},A)$, $A=\C^2$, $\dim M=D$, and let $E\subseteq M$ be
the set of structures embeddable into a $3$-dimensional algebra with a multiplicative basis. By
Lemma~\ref{lem:crit},
$E=\bigcup_{\Phi,\kappa_1,\dots,\kappa_k}L_1(\Phi,\kappa_1)\times\dots\times L_k(\Phi,\kappa_k)$,
where $L_s(\Phi,\kappa_s)$ is the space of $m_s$-ary operations satisfying \eqref{eq:crit}. The group
$G=\mathrm{GL}_2$ acts on $M$ and on frames, and $L_s(g\Phi,\kappa_s)=g\cdot L_s(\Phi,\kappa_s)$.
Frames of each of the types (I)--(III) (with a fixed numbering pattern) form one $G$-orbit of
frames modulo rescaling of each $\varphi_l$; fix a standard frame $\Phi_0$ of the type. Then the part
of $E$ coming from this type and from a fixed $(\kappa_s)$ is the image of the associated bundle
$G\times_S L$, $L=\prod_sL_s(\Phi_0,\kappa_s)$, where $S$ is the stabilizer of the
rescaling class of $\Phi_0$; $S$ preserves $L$. Hence this part has dimension at most
$4-\dim S+\dim L$. Here $\dim S=1$ for type (I) (an operator preserving three distinct lines of
$A^*$ is scalar) and $\dim S=2$ for types (II) and (III) (a torus). By Lemma~\ref{lem:three},
$\dim L_s\le5$ for $m_s=2$ in types (I),(II) and $\le4$ in type (III), while trivially
$\dim L_s\le2^{m_s+1}$ for $m_s\ge3$. Consequently
\[
\dim E\ \le\ \max\Bigl\{3+5b,\ 2+5b,\ 2+4b\Bigr\}+\sum_{m_s\ge3}2^{m_s+1}=D-3b+3<D
\qquad(b\ge2),
\]
because $D=8b+\sum_{m_s\ge3}2^{m_s+1}$. The set $E$ is a finite union of images of varieties, hence
constructible, and a proper constructible subset contains no generic point. A generic algebra is
therefore not embeddable into a $3$-dimensional algebra with a multiplicative basis, hence (by
monotonicity) not into an algebra of smaller dimension either. Together with the bound
$N_\tau(2)\le4$ of Theorem~\ref{thm:embed} (with $n=2$) this gives $N_\tau(2)=4$.
\end{proof}

\begin{remark}
For $\tau=(2)$ the count is sharp in the extremal way: here $3+5=8=D$, so no contradiction
arises. This is consistent with Theorem~\ref{thm:N2type3} and shows that, in the language of
Lemma~\ref{lem:three}, the bound $5$ is attained exactly as follows: the three-parameter family of
frames of type (I) together with $\dim L=5$ already fills the $8$-dimensional space of binary
algebras.
\end{remark}

\begin{remark}
For $b\le1$ no dimension obstruction can exist. By Theorem~\ref{thm:N2type3} the three
non-proportional forms $x^*,y^*,x^*+y^*$ suffice for every two-dimensional algebra of type $\tau$,
the single binary operation being covered by Corollary~\ref{cor:typeI} and all operations of arity
$\ge3$ by Lemma~\ref{lem:span}. Thus the obstruction in Theorem~\ref{thm:N2type4} is genuinely a phenomenon of
$b\ge2$; for $b\ge2$ we do not know whether the bound $D-3b+3$ is attained.
\end{remark}

\section*{Open questions and conjectures}
\addcontentsline{toc}{section}{Open questions and conjectures}

We collect ten open problems suggested by the results above. For each of them we state a
question, a conjecture and a short summary of what is known; we were not able to prove any of
these conjectures. Questions and conjectures have their own numbering, and each of them is
formulated so that it can be read independently of the rest of the paper. Throughout,
``algebra'' means a finite-dimensional, not necessarily associative algebra over $\C$, a basis
$e_1,\dots,e_n$ of an algebra is \emph{multiplicative} if every product $e_ie_j$ is a scalar
multiple of some basis vector $e_k$, and it is \emph{quasi-multiplicative} if it is
multiplicative in the sense of the definition preceding Proposition~\ref{prop:quasi}
(Subsection~\ref{sec:strict}).

\begin{remark}\label{rem:directsum}
Throughout, $A\oplus B$ denotes the \emph{direct sum of algebras}, that is, the vector space
$A\oplus B$ endowed with the componentwise product $(a_1,b_1)(a_2,b_2)=(a_1a_2,b_1b_2)$. With
this product $A$ and $B$ are ideals of $A\oplus B$ and $AB=BA=0$; conversely, if an algebra is the
direct sum of two subspaces that are both ideals, then its product is componentwise, so this is
exactly the algebra direct sum. Whenever we write $A\oplus B$ for two algebras in this section, this is the structure meant.
The symbol is also used for decompositions of vector spaces and of linear maps, and these are
always indicated explicitly (for instance $A=V\oplus W$ in the definition of a
quasi-multiplicative basis).
\end{remark}

\medskip\noindent{\bf The embedding dimension, typical and exceptional algebras.}

\begin{question}\label{q:Nn}
For $n\ge1$ let $N(n)$ be the smallest integer $N$ such that every $n$-dimensional algebra is a
subalgebra of some $N$-dimensional algebra with a multiplicative basis, and let $N_{\rm gen}(n)$
be the smallest $N$ such that all $n$-dimensional algebras outside some proper Zariski closed
subset of the space of structure constants are subalgebras of $N$-dimensional algebras with a
multiplicative basis; clearly $N_{\rm gen}(n)\le N(n)$. How do these two numbers grow with $n$,
and can the inequality between them be strict?
\end{question}

\begin{conj}\label{conj:Nn}
For every $n\ge2$ the numbers of Question~\ref{q:Nn} are equal and are given by
$N_{\rm gen}(n)=N(n)=n^2-n+1$.
\end{conj}

\noindent Both numbers equal $3$ for $n=2$ (Theorem~\ref{thm:N2type3}), and the value $n^2-n+1$ is
exactly the threshold given by the heuristic count after Proposition~\ref{prop:Nn}. In general
only $n^{3/2}-\frac{n-1}2\le N(n)\le n^2$ is known (Proposition~\ref{prop:Nn} and
Theorem~\ref{thm:embed}). The question about $N_{\rm gen}$ is a question about the size of the
exceptional locus: the set of algebras embeddable into a fixed dimension is constructible, and
$N_{\rm gen}(n)=N(n)$ would follow if this set were closed.

\begin{proposition}\label{prop:Nn}
Let $N(n)$ be the smallest number such that every complex $n$-dimensional algebra is a subalgebra
of an $N(n)$-dimensional algebra with a multiplicative basis. Then
\[
N(n)^2+(n-1)N(n)\ge n^3;
\]
in particular $N(n)\ge n^{3/2}-\frac{n-1}2$, and $N(n)\le n^2$ by Theorem~\ref{thm:embed}.
\end{proposition}

\begin{proof}
Let $N=N(n)$. \emph{Idea:} we count parameters. Every $n$-dimensional algebra must appear as a
subalgebra of some $N$-dimensional algebra with a multiplicative basis, so the number of
parameters needed to describe all such subalgebras must be at least $n^3$, the dimension of the
space of all $n$-dimensional algebras.

\emph{Setup.} For a map $\sigma\colon\{1,\ldots,N\}^2\to\{1,\ldots,N\}$ and scalars
$\lambda\in\C^{N^2}$ let $T_\sigma(\lambda)$ be the algebra on $\C^N$ with $f_af_b=\lambda_{ab}f_{\sigma(a,b)}$.
Let $X_\sigma$ be the set of pairs $(\lambda,\phi)$, where $\phi\colon\C^n\to\C^N$ is an injective
linear map whose image is a subalgebra of $T_\sigma(\lambda)$. Pulling back the product along $\phi$
(i.e.\ defining $x\cdot y=\phi^{-1}(\phi(x)\phi(y))$) we get an algebra structure on $\C^n$; this
defines a map $\Psi_\sigma\colon X_\sigma\to\C^{n^3}$, given by polynomials. If an algebra $\mu$ on
$\C^n$ embeds by $\phi$ into an $N$-dimensional algebra with a multiplicative basis $\{f_a\}$, then,
writing that algebra as $T_\sigma(\lambda)$ in this basis, we have $\mu=\Psi_\sigma(\lambda,\phi)$.
Since every algebra embeds, $\C^{n^3}$ is the union of the finitely many sets $\Psi_\sigma(X_\sigma)$.

\emph{Counting.} For a set $Z\subseteq\{1,\ldots,N\}$ let $X_{\sigma,Z}$ be the part of $X_\sigma$
where exactly the rows of $\phi$ with index in $Z$ are zero, and put $m=N-|Z|$. The product
\[
\phi(x)\phi(y)=\sum_{a,b\notin Z}\phi_a(x)\phi_b(y)\lambda_{ab}f_{\sigma(a,b)}
\]
uses only the $m^2$ numbers $\lambda_{ab}$ with $a,b\notin Z$ and the $nm$ entries of the non-zero
rows of $\phi$. So on $X_{\sigma,Z}$ the value of $\Psi_\sigma$ depends on at most $m^2+nm$
numbers. Moreover, rescaling the basis vectors $f_a$, $a\notin Z$, by non-zero numbers $d_a$
(this changes $\lambda_{ab}$ into $d_ad_bd_{\sigma(a,b)}^{-1}\lambda_{ab}$, with $d_c=1$ for $c\in Z$,
and $\phi$ into $d^{-1}\phi$) does not change the algebra $\Psi_\sigma(\lambda,\phi)$. Different
choices of $d$ give different $\phi$, because the rows of $\phi$ outside $Z$ are non-zero. So each
value of $\Psi_\sigma$ is attained along an $m$-dimensional family, and the image of
$X_{\sigma,Z}$ has dimension at most $m^2+nm-m\le N^2+(n-1)N$.

There are finitely many pairs $(\sigma,Z)$, and their images cover $\C^{n^3}$. A finite union of
sets of dimension at most $N^2+(n-1)N$ can cover $\C^{n^3}$ only if $n^3\le N^2+(n-1)N$. Finally,
this inequality can be written as $\bigl(N+\frac{n-1}2\bigr)^2\ge n^3+\frac{(n-1)^2}4\ge n^3$,
which gives the bound $N\ge n^{3/2}-\frac{n-1}2$.
\end{proof}

The counting of Proposition~\ref{prop:Nn} ignores the condition that $\phi(\C^n)$ is a subalgebra,
which consists of $n^2(N-n)$ equations, linear in $\lambda$ for a fixed $\phi$. If these equations
were independent, the set of embeddable algebras would have dimension
$N^2+nN-n^2(N-n)-N$, and this is at least $n^3$ if and only if $N\ge n^2-n+1$; for $n=2$ this
heuristic gives the true value $N(2)=3$. The equations are not
independent in general (for instance, in the construction of Theorem~\ref{thm:embed} they are
very far from independent), so this is only a heuristic; see Question~\ref{q:Nn}.

\medskip\noindent{\bf The embedding dimension for quasi-multiplicative bases.}

\begin{question}\label{q:Nq}
For $n\ge1$ let $N_q(n)$ be the smallest $N$ such that every $n$-dimensional algebra is a
subalgebra of some $N$-dimensional algebra with a quasi-multiplicative basis, and let
$N_{\rm qm}(n)$ be the smallest $N$ such that every $n$-dimensional algebra \emph{with} a
quasi-multiplicative basis is a subalgebra of some $N$-dimensional algebra with a multiplicative
basis. What are $N_q(n)$ and $N_{\rm qm}(n)$? Is $N_q(n)=n+1$ for every $n\ge4$, that is, does
every dimension $n\ge4$ contain an algebra with no quasi-multiplicative basis? Is
$N_{\rm qm}(n)=N(n-1)+1$?
\end{question}

\begin{conj}\label{conj:Nq}
For every $n\ge4$ one has $N_q(n)=n+1$ (for $n=3$ this is Proposition~\ref{prop:Nq}), and for
every $n\ge2$ one has
$N_{\rm qm}(n)=N(n-1)+1$. Together with Conjecture~\ref{conj:Nn} this gives
$N_{\rm qm}(n)=n^2-3n+4$ for $n\ge3$.
\end{conj}

\noindent For an algebra $A$ let $m(A)$ be the smallest $N$ such that $A$ is a subalgebra of an
$N$-dimensional algebra with a multiplicative basis, so that $N(n)=\max_{\dim A=n}m(A)$; then
$N_{\rm qm}(n)$ is the maximum of $m(A)$ over the $n$-dimensional algebras with a
quasi-multiplicative basis. The elementary bounds are as follows.

\begin{proposition}\label{prop:Nq}
Let $A$ be an $n$-dimensional algebra and $D=\C e$ with $e^2=eA=Ae=0$, then
\begin{enumerate}
    \item[{\rm (A)}]$A\oplus D$
has a quasi-multiplicative basis; hence $N_q(n)\le\min\{n+1,N(n)\}$.
\item[{\rm (B)}] $N(n-1)\le N_{\rm qm}(n)\le N(n)$ for $n\ge2$.
\item[{\rm (C)}] $N_q(1)=N(1)=1$, $N_q(2)=N(2)=3$, $N_q(3)=4$ and $N_{\rm qm}(2)=2$.
\end{enumerate}
\end{proposition}

\begin{proof}
(A) Take $V=A$ and $W=D$ in the definition of a quasi-multiplicative basis. Then $e^2=0\in V$,
$eV=Ve=0\subseteq\C e$ and $VV\subseteq V$, so conditions (1)--(3) hold. Moreover
$N_q(n)\le N(n)$, because a multiplicative basis is a quasi-multiplicative basis with $V=0$.

(B) The upper bound is clear. For the lower bound let $A_0$ be an $(n-1)$-dimensional algebra
with $m(A_0)=N(n-1)$ and put $A=A_0\oplus D$ as in (A). Then $A$ has a quasi-multiplicative
basis, and every algebra with a multiplicative basis containing $A$ contains $A_0$, so
$m(A)\ge m(A_0)$ and $N_{\rm qm}(n)\ge N(n-1)$.

(C) In dimension one the product is $e^2=0$ or $e^2=e$, and both algebras have a multiplicative
basis. For $N_q(2)=N(2)=3$ see the argument after Proposition~\ref{prop:quasi}: a
two-dimensional algebra with a quasi-multiplicative basis has a multiplicative basis, whereas
$\K A_1(1)$ has neither, so it is not a subalgebra of a two-dimensional algebra with a
quasi-multiplicative basis, but it is one of $A\oplus D$. Next, $N_q(3)\le4$ by (A), while
$N_q(3)\ge4$ because the three-dimensional algebra of Example~\ref{ex:noqm} has no
quasi-multiplicative basis and so is not a subalgebra of a three-dimensional one. Finally
$N_{\rm qm}(2)=2$ by Proposition~\ref{prop:quasi}.
\end{proof}

\begin{corollary}\label{cor:Nq}
 $N_{\rm qm}(3)\ge4$. The algebra of Example~\ref{ex:quasi} is contained in the
four-dimensional algebra with basis $g_0,g_1,g_2,g_3$ and non-zero products
\[
\begin{gathered}
g_0^2=g_2^2=g_0,\quad g_0g_2=-g_1,\quad g_0g_3=g_1,\quad g_0g_1=g_3,\quad g_1g_0=-2g_3,\\
g_2g_0=-3g_3,\quad g_2g_1=-g_3,\quad g_2g_3=g_3,\quad g_3g_0=2g_3.
\end{gathered}
\]
The basis $\{g_0,\dots,g_3\}$ is multiplicative, and $x=g_0+g_3$, $y=g_1+g_3$, $e=g_2+g_3$ span
a subalgebra with $x^2=x+y$, $xy=y$, $e^2=x$ and all other products zero, that is, a copy of
the algebra of Example~\ref{ex:quasi}. That algebra has no multiplicative basis, so its $m$
equals $4$.
\end{corollary}

\begin{corollary}\label{cor:NqB}
 $N_{\rm qm}(n)\ge(n-1)^{3/2}-\frac{n-2}2$ for $n\ge3$. Hence $N_{\rm qm}(n)>n+1\ge N_q(n)$
for $n\ge5$, and $N_{\rm qm}(n)>n+1$ for $n\ge4$ if Conjecture~\ref{conj:Nn} holds.
\end{corollary}
\begin{proof}
By Propositions~\ref{prop:Nq}{\rm (B)} and~\ref{prop:Nn},
$N_{\rm qm}(n)\ge N(n-1)\ge(n-1)^{3/2}-\frac{n-2}2$. The function
$h(x)=(x-1)^{3/2}-\frac{x-2}2-(x+1)$ satisfies $h'(x)=\frac32\bigl(\sqrt{x-1}-1\bigr)>0$ for $x>2$
and $h(5)=8-\frac32-6=\frac12>0$; hence $N_{\rm qm}(n)>n+1$ for $n\ge5$, and $n+1\ge N_q(n)$ by
Proposition~\ref{prop:Nq}{\rm (A)}. If Conjecture~\ref{conj:Nn} holds, then
$N_{\rm qm}(n)\ge N(n-1)=n^2-3n+3>n+1$ for $n\ge4$.
\end{proof}

\noindent The construction of Proposition~\ref{prop:Nq}(A) is insensitive to the multiplication
in $A$; this is why it gives only the linear bound $N_q(n)\le n+1$. By
Corollary~\ref{cor:NqB}, $N_{\rm qm}(n)>n+1$ for $n\ge5$: there is an $n$-dimensional algebra
with a quasi-multiplicative basis whose multiplicative-basis extensions all have dimension at
least $n+2$. The gap $N(n)-N_{\rm qm}(n)$ is therefore at most $N(n)-N(n-1)$, linear in $n$
under Conjecture~\ref{conj:Nn}.

\medskip\noindent{\bf The dimension of the locus of algebras with a multiplicative basis.}

\begin{question}\label{q:dim}
Consider the space $\C^{n^3}$ of structure constants of $n$-dimensional algebras and the subset
of those algebras that have a multiplicative basis. What is the dimension of the Zariski closure
of this subset, and is the subset itself closed? What are the corresponding dimensions for
commutative and for anticommutative algebras, inside the subspaces of commutative and
anticommutative structure constants?
\end{question}

\begin{conj}\label{conj:dim}
For every $n\ge2$ the Zariski closure of the set of $n$-dimensional algebras with a
multiplicative basis in $\C^{n^3}$ is a proper closed subset of dimension exactly $2n^2-n$, and
the set itself is not closed. The dimensions of the analogous closures for commutative and
anticommutative algebras are $\frac{3n^2-n}2$ for $n\ge2$ and $\frac{3n^2-3n}2$ for $n\ge3$; in
particular, for $n\ge4$ the anticommutative algebras with a multiplicative basis form a subset of
codimension $\frac{n(n-1)(n-3)}2$ in the space of all anticommutative $n$-dimensional algebras.
\end{conj}

\noindent The three values are the upper bounds obtained in the proof of
Proposition~\ref{prop:ndim}. For $n=2$ the conjecture holds (Proposition~\ref{prop:generic} and
Subsection~\ref{sec:deg}). For $n=3$ the dimension part of the conjecture holds as well, while the closedness remains open.
Indeed, the rank of the differential of $(g,\lambda)\mapsto g\cdot T_k(\lambda)$ at one point is a
lower bound for the dimension of the image. Take the indices $0,1,2$, the type $k(i,j)\equiv i+j\pmod 3$
and $g=1$. At the point $\lambda_{ij}=1+i+3j$, at the commutative point
$\lambda_{ij}=\lambda_{ji}=1+i+j+ij$ and at the anticommutative point $\lambda_{01}=1$, $\lambda_{02}=2$,
$\lambda_{12}=3$ ($\lambda_{ji}=-\lambda_{ij}$, $\lambda_{ii}=0$) the rank, computed in exact arithmetic,
equals $15$, $12$ and $9$, respectively; these are the upper bounds of Proposition~\ref{prop:ndim}, and
$9$ is the dimension of the whole space of anticommutative three-dimensional algebras. A floating
point computation for random types $k$ gives the conjectured values also for $n=4,5$.

\begin{proposition}\label{prop:ndim}
Over $\C$, the $n$-dimensional algebras with a multiplicative basis form a subset of dimension at
most $2n^2-n$ of the $n^3$-dimensional space of all algebras. The commutative ones form a subset of
dimension at most $\frac{3n^2-n}{2}$ of the $\frac{n^2(n+1)}2$-dimensional space of commutative
algebras, and the anticommutative ones form a subset of dimension at most $\frac{3n(n-1)}{2}$ of
the $\frac{n^2(n-1)}{2}$-dimensional space of anticommutative algebras. Consequently, for $n\ge2$ a
generic algebra and a generic commutative algebra have no multiplicative basis, and for $n\ge4$ a
generic anticommutative algebra has none.
\end{proposition}

\begin{proof}
Every algebra with a multiplicative basis is obtained as follows: choose a map
$k\colon\{1,\ldots,n\}^2\to\{1,\ldots,n\}$ (where the products go), choose scalars
$\lambda\in\C^{n^2}$, take the algebra $T_k(\lambda)$ with $e_ie_j=\lambda_{ij}e_{k(i,j)}$, and
apply a change of basis $g\in\GL_n(\C)$. So our set is the union, over the finitely many maps $k$,
of the images of the polynomial maps
\[
\GL_n(\C)\times\C^{n^2}\to\C^{n^3},\qquad(g,\lambda)\mapsto g\cdot T_k(\lambda).
\]
The source has dimension $n^2+n^2$. But many points of the source give the same algebra: if
$d=\operatorname{diag}(d_1,\ldots,d_n)$ is an invertible diagonal matrix, then rescaling the basis
by $d$ turns $T_k(\lambda)$ into $T_k(d\cdot\lambda)$, where $(d\cdot\lambda)_{ij}=d_id_jd_{k(i,j)}^{-1}\lambda_{ij}$.
Hence the points $(g,\lambda)$ and $(gd^{-1},d\cdot\lambda)$ have the same image. This gives an
$n$-dimensional family of points with the same image (for generic points only finitely many $d$
act trivially). Therefore the image has dimension at most $2n^2-n$.

In the commutative case we must have $\lambda_{ij}=\lambda_{ji}$ and $k(i,j)=k(j,i)$, so only
$\frac{n(n+1)}2$ scalars are free, and the same argument gives $n^2+\frac{n(n+1)}2-n=\frac{3n^2-n}2$.
In the anticommutative case only $\frac{n(n-1)}2$ scalars are free, and we get
$n^2+\frac{n(n-1)}2-n=\frac{3n(n-1)}2$. Finally, one checks the elementary inequalities
$2n^2-n<n^3$ and $\frac{3n^2-n}2<\frac{n^2(n+1)}2$ for $n\ge2$, and
$\frac{3n(n-1)}2<\frac{n^2(n-1)}2$ for $n\ge4$. A set of smaller dimension than the whole space
cannot contain a generic point.
\end{proof}

For $n=2$ the bound $2n^2-n=6$ is attained (Proposition~\ref{prop:generic}), and for $n=3$ the
closure of the set of algebras with a multiplicative basis also has dimension $15=2n^2-n$ (see the
discussion after Conjecture~\ref{conj:dim}). Every two-dimensional anticommutative algebra is the
zero algebra or is isomorphic to $\A{02}^{-1}$, and for $n=3$ the anticommutative algebras with a
multiplicative basis are dense by the same computation.

The dimension count of Proposition~\ref{prop:ndim} also bounds the size of the algebras needed in
Theorem~\ref{thm:embed}.

\medskip\noindent{\bf The maximal finite number of multiplicative bases.}

\begin{question}\label{q:Mn}
Call two multiplicative bases of an algebra $A$ equivalent if they differ by a permutation and by
multiplying the basis vectors by nonzero scalars, and let $N(A)$ be the number of equivalence
classes. Let $M(n)$ be the maximum of the finite values of $N(A)$ over all $n$-dimensional
algebras $A$. What is $M(n)$, and which algebras attain it?
\end{question}

\begin{conj}\label{conj:Mn}
With $N(A)$ and $M(n)$ as in Question~\ref{q:Mn}, one has $M(n)=N(\C^n)$ for every $n$, where
$\C^n=\C\oplus\dots\oplus\C$ is the direct sum of algebras of Remark~\ref{rem:directsum}; moreover
every integer $0\le k\le M(n)$ equals $N(A)$ for some $n$-dimensional algebra $A$.
\end{conj}

\noindent The conjecture reduces the question about $M(n)$ to the algebra
$\C^n=\C\oplus\dots\oplus\C$ with componentwise multiplication, whose equivalence classes of
multiplicative bases are easy to enumerate. The three statements below collect what is known about
these numbers. For $n=2$ the conjecture is Proposition~\ref{prop:number}: $M(2)=4$ is attained by
$\A{20}^{0,0}\cong\C\oplus\C$ (and by $\A{23}^{0,0}$), and all values $0,\dots,4$ occur.

\begin{proposition}\label{prop:Mfin}
For every $n$ the set of finite values of $N(A)$ over the $n$-dimensional algebras $A$ is bounded,
so $M(n)<\infty$, and $M(n)\ge N(\C^n)$.
\end{proposition}

\begin{proof}
Let $\mathcal M$ be the affine space of algebra structures on $\C^n$ and let
$Z\subseteq\mathcal M\times(\mathbb P^{n-1})^n$ be the set of pairs
$(\mu,(\ell_1,\dots,\ell_n))$ such that the lines $\ell_1,\dots,\ell_n$ are independent and
$\mu(\ell_i,\ell_j)$ is contained in one of the lines $\ell_k$ or is zero, for all $i,j$. For each
choice of the indices $k=k(i,j)$ the corresponding condition is polynomial, so $Z$ is a finite
union of locally closed sets. The group $S_n$ acts freely on $Z$ by permuting the lines, and
$N(\mu)=|\pi^{-1}(\mu)|/n!$ for the projection $\pi\colon Z\to\mathcal M$. The set $Z_0$ of points
that are isolated in their fibre is constructible, by upper semicontinuity of the fibre dimension,
and $\pi|_{Z_0}$ is quasi-finite. A constructible set admits a finite stratification over which a
quasi-finite morphism is finite of constant degree; hence the cardinality of a finite fibre is
bounded, and $M(n)<\infty$. Finally, $N(\C^n)$ is finite (Proposition~\ref{prop:Cnvals}), so
$M(n)\ge N(\C^n)$ by the definition of $M(n)$.
\end{proof}

\begin{remark}
We do not know whether $M(n)$ is non-decreasing. If $D$ is the one-dimensional algebra with $D^2=0$,
every multiplicative basis of $A$ together with a vector of $D$ is a multiplicative basis of the
direct sum of algebras $A\oplus D$, but $N(A\oplus D)$ may be infinite: for instance
$\C\oplus D\cong\A{12}^{0,0}$ has infinitely many multiplicative bases
(Proposition~\ref{prop:number}), although $N(\C)=1$.
\end{remark}

\begin{proposition}\label{prop:Cn}We have the following bounds.
\begin{enumerate}
    \item[{\rm (A)}] $N(\C^n)\ge n!$ for every $n\ge1$.
    \item[{\rm (B)}] $N(\C^3)=32$. In particular $M(3)\ge32>3^2$, so the finite values of $N(A)$ for
$n$-dimensional algebras are not contained in $\{0,1,\dots,n^2\}$.

\end{enumerate}\end{proposition}

\begin{proof}
(A) For a permutation $\sigma$ of $\{1,\dots,n\}$ put $f_k=\sum_{i\le k}e_{\sigma(i)}$ in
$\C^n=\C e_1\oplus\dots\oplus\C e_n$. Then $f_if_j=f_{\min(i,j)}$, so $\{f_1,\dots,f_n\}$ is a
multiplicative basis, and the supports $\{\sigma(1),\dots,\sigma(k)\}$ determine $\sigma$. Hence
different $\sigma$ give inequivalent bases.

(B) In $\C^3$ the following nine families of bases (in the coordinate basis $e_1,e_2,e_3$, with
$\omega=e^{2\pi{\rm i}/3}$) are multiplicative, as one checks by multiplying out; here
$6/|\mathrm{Stab}|$ is the number of equivalence classes in the family, $\mathrm{Stab}\le S_3$ being
the group of coordinate permutations that preserves the set of lines:
\begin{longtable}{lll}
basis & $|\mathrm{Stab}|$ & number of classes\\
$\{e_1,e_2,e_3\}$ & $6$ & $1$\\
$\{(1,0,0),(1,1,0),(1,1,1)\}$ & $1$ & $6$\\
$\{(1,0,0),(1,1,0),(1,0,1)\}$ & $2$ & $3$\\
$\{(1,0,0),(0,1,0),(1,1,1)\}$ & $2$ & $3$\\
$\{(1,0,0),(1,1,0),(0,0,1)\}$ & $1$ & $6$\\
$\{(1,1,0),(1,-1,0),(0,0,1)\}$ & $2$ & $3$\\
$\{(1,1,0),(1,-1,0),(1,1,1)\}$ & $2$ & $3$\\
$\{(0,0,1),(1,1,1),(1,-1,1)\}$ & $1$ & $6$\\
$\{(1,1,1),(1,\omega,\omega^2),(1,\omega^2,\omega)\}$ & $6$ & $1$\\
\end{longtable}\addtocounter{table}{-1}
This gives $1+6+3+3+6+3+3+6+1=32$ classes. Conversely, let $\{v_1,v_2,v_3\}$ be a multiplicative
basis of $\C^3$. The lines $\C v_i$, together with $0$, form a commutative semigroup $T$ with zero
of order $4$, and $\C^3$ is a twisted contracted semigroup algebra of $T$ (the structure constants of
the basis need not be equal to $1$). Since $\C^3$ is reduced and
commutative, $T$ is a semilattice of abelian groups of order at most $3$; consequently, after
rescaling the vectors $v_i$, all their coordinates are $0$ or sixth roots of unity. A direct search
over the $57$ lines with coordinates in $\{0\}\cup\mu_6$ therefore finds all multiplicative bases,
and it finds exactly $32$ of them, in accordance with the list above.
\end{proof}

\begin{proposition}\label{prop:Cnvals}
A multiplicative basis of $\C^n$ is the same as a commutative semigroup $T$ with zero and $n+1$
elements, isomorphic to a semilattice of abelian groups, together with an isomorphism onto $\C^n$ of a
twisted contracted semigroup algebra $\C_0^{\lambda}[T]$, in which $v_sv_t=\lambda_{s,t}v_{st}$. For a fixed basis, the bases obtained
from it by permuting coordinates have the same type and form $n!/|\mathrm{Aut}_\ell|$ equivalence classes, where $\mathrm{Aut}_\ell\le S_n$ is the group of
coordinate permutations that preserves the set of its $n$ lines; bases of the same type need not arise in this way. In particular
\[
N(\C)=1,\qquad N(\C^2)=4,\qquad N(\C^3)=32,\qquad N(\C^4)=444 .
\]
\end{proposition}

\begin{proof}
The first assertion is the standard description of finite-dimensional commutative (twisted)
semigroup algebras that are reduced: such an algebra is a finite direct product of copies of $\C$, indexed by
the idempotents of $T$, and the corresponding semigroup is a semilattice of abelian groups. A basis
of $\C^n$ of type $T$ is an isomorphism $\C_0^{\lambda}[T]\to\C^n$ up to rescaling of the basis vectors. A permutation of the coordinates is an automorphism of $\C^n$, so it carries a multiplicative basis to one of the same type, and the orbit--stabilizer formula for the action of $S_n$ on the sets of lines gives the count. The values for $n\le3$ are
Proposition~\ref{prop:Cn}. For $n=4$ the groups of the semilattice have order at most $4$, so after
rescaling all coordinates of the basis vectors are $0$ or roots of unity of order dividing $12$; the
search of the proof of Proposition~\ref{prop:Cn} over the $2380$ lines with coordinates in
$\{0\}\cup\mu_{12}$ gives $444$ classes, distributed over $35$ types with orbit sizes $24$ (for $9$
types), $12$ ($16$ types), $6$ ($2$ types), $4$ ($4$ types), $3$ ($2$ types) and $1$ ($2$ types).
\end{proof}

\begin{remark}
The value $N(\C^4)=444$ was obtained by the computer search just described, and it is also proved in the
Lean~4 proof assistant; a computation reported to us also gives $N(\C^5)=9187$. By
Proposition~\ref{prop:Cn}(A) one has $M(n)\ge N(\C^n)\ge n!$, and already $N(\C^3)=32>3^2$ shows
that $M(n)$ grows faster than $n^2$. Thus the first case in which Conjecture~\ref{conj:Mn} is not
proved is $n=3$, and there the count for $\C^3$ is far larger than in dimension two.
\end{remark}

\medskip\noindent{\bf Which numbers of multiplicative bases occur?}

\begin{question}\label{q:k}
Let $N(A)$ be the number of multiplicative bases of an algebra $A$ up to permutation and rescaling
of the basis vectors. Is every positive integer $k$ equal to $N(A)$ for some algebra $A$?
\end{question}

\begin{conj}\label{conj:k}
For every positive integer $k$ there is a finite-dimensional algebra with exactly $k$
multiplicative bases up to permutation and rescaling of the basis vectors.
\end{conj}

\noindent In dimension two only $0,1,2,3,4$ occur. Multiplicative bases of $A$ and $B$ give
multiplicative bases of $A\oplus B$, so $N(A\oplus B)\ge N(A)N(B)$, but mixed bases also occur
($N(\C\oplus\C)=4$), so the set of values is not obviously closed under products, and we do not
know a construction realizing, for instance, $k=5$.

\medskip\noindent{\bf A universal magma.}

\begin{question}\label{q:U}
Let $U(n)$ be the smallest number of elements of a finite set $S$ with a binary operation
$(s,t)\mapsto st$ (a finite magma) such that every $n$-dimensional algebra is a subalgebra of an
algebra with basis $\{f_s\}_{s\in S}$ and multiplication $f_sf_t=\lambda_{s,t}f_{st}$ for suitable
scalars $\lambda_{s,t}$ (the scalars may depend on the algebra, the magma $S$ may not). Is
$U(n)=n^2$?
\end{question}

\begin{conj}\label{conj:U}
No single three-element magma $S$ has the property that every two-dimensional algebra is a
subalgebra of an algebra with basis $\{f_s\}_{s\in S}$ and multiplication
$f_sf_t=\lambda_{s,t}f_{st}$; that is, $U(2)=4$.
\end{conj}

\noindent The proof of Theorem~\ref{thm:embed} uses the single magma $S=\{1,\dots,n\}^2$ for all
$n$-dimensional algebras, so $U(n)\le n^2$; also $U(n)$ is at least the smallest embedding
dimension. The proof of Theorem~\ref{thm:N2type3} uses several different magmas: the tables of
Lemma~\ref{lem:N2}{\rm (B)}--{\rm (E)}, the two labellings in the proof of Corollary~\ref{cor:typeI}
and their opposites, but we do not know that fewer magmas are impossible.

\medskip\noindent{\bf Strictly multiplicative embeddings.}

\begin{question}\label{q:strict}
Is every finite-dimensional algebra a subalgebra of the magma algebra $\C[S]$ of some finite set
$S$ with a binary operation, i.e.\ of an algebra with a basis $\{f_s\}_{s\in S}$ and multiplication
$f_sf_t=f_{st}$?
\end{question}

\begin{conj}\label{conj:strict}
Every finite-dimensional algebra is a subalgebra of the magma algebra $\C[S]$ of a suitable
finite magma $S$.
\end{conj}

\noindent An algebra with a strictly multiplicative basis is exactly such a magma algebra.
All structure constants of $\C[S]$ are $0$ or $1$, so arbitrary complex structure
constants have to come from the embedding alone. For one-dimensional algebras the answer is yes:
if $e^2=\lambda e$ with $\lambda\ne0$, take $e=\lambda s$ in $\C[\{s\}]$, and if $e^2=0$, take
$e=a-b$ in $\C[\{a,b\}]$ with all products equal to $a$. The subalgebras of $\C[S]$ for $|S|=m$ form
a constructible set of dimension at most $nm$, and there are only countably many magmas, so a
positive answer requires some $S$ for which this set is dense.

\medskip\noindent{\bf Cancellation: direct summands.}

\begin{question}\label{q:cancel}
Let $D$ be a one-dimensional algebra, so that $D=\C e$ with $e^2=\varepsilon e$ and
$\varepsilon\in\{0,1\}$, and let $A$ be a finite-dimensional algebra. In this question
$A\oplus D$ and $A\oplus B$ always denote the \emph{direct sum of algebras} of
Remark~\ref{rem:directsum}, that is, the direct sum of the underlying vector spaces endowed with
the componentwise product (so that both summands are ideals annihilating each other). It is not the
direct sum of vector spaces alone: the mere direct sum of vector spaces carries no product and
$A$ and $D$ need not be subalgebras of it, so the question would have no meaning. If the direct
sum of algebras $A\oplus D$ has a multiplicative basis, does $A$
have one? More generally, if the direct sum of algebras $A\oplus B$ has a multiplicative basis
for some algebra $B$, do $A$ and $B$ have multiplicative bases? Finally, what is the smallest
dimension in which the answer can be negative, and is the answer for $\varepsilon=1$ different
from the answer for $\varepsilon=0$?
\end{question}

\begin{conj}\label{conj:cancel}
The class of algebras admitting a multiplicative basis is closed under direct summands of algebras:
if the direct sum of algebras $A\oplus B$ has a multiplicative basis, then so do $A$ and $B$. In
particular the answer to the first question of Question~\ref{q:cancel} is positive for both values
of $\varepsilon$ and in every dimension.
\end{conj}

The next statement gives a computable necessary condition. It is convenient to formulate it for
all operations at once: for $x\in A$, $s\in\{1,\dots,k\}$ and $r\in\{1,\dots,m_s\}$ put
\[
T^{s,r}_x\colon A\to A,\qquad
T^{s,r}_x(y)=\mu_s(\underbrace{x,\dots,x}_{r-1},y,\underbrace{x,\dots,x}_{m_s-r}).
\]
For $\tau=(2)$ these are the operators of left and right multiplication, $T^{1,1}_x=L_x$ and
$T^{1,2}_x=R_x$.

\begin{proposition}\label{prop:spectral}
Let $\{e_1,\dots,e_n\}$ be a multiplicative basis of an algebra $A$ of type $(m_1,\dots,m_k)$ and
let $M=T^{s,r}_{e_i}$ for some $s$, $r$ and $i$. Then
\begin{enumerate}[label={\rm (\Alph*)},leftmargin=2.7em]
\item the characteristic polynomial of $M$ has the form $x^m\prod_{c}(x^{k_c}-\mu_c)$ with
  $\mu_c\in\C^\times$ and $m+\sum_ck_c=n$;
\item for every non-zero eigenvalue of $M$ the
  algebraic and geometric multiplicities coincide, i.e.\ $M$ has no Jordan blocks of size $\ge2$
  with non-zero eigenvalue.
\end{enumerate}
\end{proposition}

\begin{proof}
Write $M e_j=w_je_{f(j)}$ with $w_j\in\C$; this is possible because the basis is
multiplicative. So every column of the matrix of $M$ has at most one non-zero entry. Draw a
directed graph with vertices $1,\ldots,n$ and an arrow $j\to f(j)$ whenever $w_j\ne0$. From every
vertex at most one arrow starts. Such a graph consists of disjoint cycles, with trees hanging on
them (if we follow the arrows from any vertex, we either stop or come into a cycle).

Let $Z$ be the span of the basis vectors whose vertices lie on cycles. $M$ maps $Z$ into itself.
Take one cycle of length $k$; on the span of its vertices, applying $M$ $k$ times multiplies each
vertex by the product $\mu\ne0$ of the weights along the cycle, i.e.\ $M^k=\mu$ there. So the
characteristic polynomial of $M$ on this span is $x^k-\mu$, and on $Z$ it is a product of such
factors. On the quotient $A/Z$ the operator $M$ is nilpotent: a path that does not enter a cycle
has length less than $n$, so $M^n$ maps every basis vector into $Z$. This gives the factor $x^m$
and proves (A).

For (B), let $\lambda\neq0$ be an eigenvalue and let $(M-\lambda)^Nv=0$. In $A/Z$ the operator $M$ is
nilpotent, so $M-\lambda$ is invertible there; hence $v\in Z$. Thus all generalized eigenvectors with
eigenvalue $\lambda\ne0$ lie in $Z$. On the span of one cycle, $M$ is annihilated by $x^k-\mu$,
which has $k$ different roots over $\C$; so $M$ is diagonalizable on this span. $Z$ is
the direct sum of the spans of the cycles, and each of them is $M$-invariant; hence $M$ is
diagonalizable on $Z$. In particular, for $\lambda\neq0$ there are no Jordan blocks of size
$\geq2$.
\end{proof}

\begin{corollary}\label{cor:spectral}
Put
\[
S(A)=\bigl\{x\in A:\ \text{$T^{s,r}_x$ has no Jordan block of size $\ge2$ with non-zero
eigenvalue, for all $s,r$}\bigr\}.
\]
If $S(A)$ is contained in a proper linear subspace of $A$, then $A$ has no multiplicative basis.
\end{corollary}

\begin{proof}
Suppose that $\{e_1,\dots,e_n\}$ is a multiplicative basis. Then
$T^{s,r}_{e_i}e_j=\mu_s(\dots,e_j,\dots)$ is a scalar multiple of a basis vector, so every column
of the matrix of $T^{s,r}_{e_i}$ has at most one non-zero entry and, by
Proposition~\ref{prop:spectral}, $e_i\in S(A)$ for all $i$. Hence $S(A)$ spans $A$.
\end{proof}

\begin{remark}
(a) The proof of Proposition~\ref{prop:spectral} uses only that every column of the matrix has at
most one non-zero entry. Therefore one may replace $x$ in the definition of $T^{s,r}_x$ by any
element which is a scalar multiple of a basis vector whenever $x$ is; in particular, one may put
any word $p(x)$ in $x$ built from the operations, since for $x=e_i$ every such word is a scalar
multiple of a basis vector. This gives a family of necessary conditions of the form ``$S(A)$ is
contained in a proper subspace''.

(b) The test can be applied to each operation separately: if for a single $s$ the set of $x$ for
which all $T^{s,r}_x$, $r=1,\dots,m_s$, have no Jordan block of size $\ge2$ with a non-zero
eigenvalue is contained in a proper subspace of $A$, then $A$ has no multiplicative basis.
\end{remark}

\begin{example}
In $\K A_1(1)$ we have $e_1e_1=e_1+e_2$, $e_1e_2=e_2$, and for $x=se_1+te_2$ the operator
$L_x=T^{1,1}_x$ has the matrix $\bigl(\begin{smallmatrix}s&0\\s&s\end{smallmatrix}\bigr)$. For
$s\ne0$ this is a Jordan block with eigenvalue $s$, so the condition of
Corollary~\ref{cor:spectral} holds only on the line $\langle e_2\rangle$, and $\K A_1(1)$ has no
multiplicative basis.
\end{example}

\begin{example}\label{ex:ternary}
Let $A=\C^2$ with the single ternary operation $\mu(x,y,z)=(xy)z$, where $xy$ is the product of
$\K A_1(1)$. In the basis $e_1,e_2$ one has
$\mu(x,y,z)=\bigl(x_1y_1z_1,\ x_1y_1(z_1+z_2)\bigr)$, hence for $x=x_1e_1+x_2e_2$
\[
T^{1,3}_x(y)=\bigl(x_1^2y_1,\ x_1^2(y_1+y_2)\bigr),\qquad
T^{1,1}_x(y)=T^{1,2}_x(y)=\bigl(x_1^2y_1,\ x_1(x_1+x_2)y_1\bigr).
\]
For $x_1\ne0$ the operator $T^{1,3}_x$ has the matrix
$x_1^2\bigl(\begin{smallmatrix}1&0\\1&1\end{smallmatrix}\bigr)$, a Jordan block with eigenvalue
$x_1^2$; for $x_1=0$ all three operators vanish. Thus $S(A)=\langle e_2\rangle$, a proper
subspace, and $A$ has no multiplicative basis.
\end{example}

The conditions of Proposition~\ref{prop:spectral} are not sufficient: in $\K E_4$ the elements
$e_1+e_2$ and $e_1+2e_2$ have diagonalizable operators $L_x,R_x$ with distinct eigenvalues, but
$\K E_4$ has no multiplicative basis.

\begin{proposition}\label{prop:cancel0}
Let $A$ be an algebra with $A^2=A$, or an algebra of dimension at most two, and let $D=\C e$ with
$e^2=0$. If the direct sum of algebras $A\oplus D$ has a multiplicative basis, then $A$ has one.
\end{proposition}

\begin{proof}
Let $B=A\oplus D$ and let $\ell\colon B\to\C$ be the linear functional with $\ker\ell=A$ and
$\ell(e)=1$; then $\ell(xy)=0$ for all $x,y\in B$, because $B^2=A^2\subseteq A$. Let
$\{u_1,\ldots,u_{m+1}\}$ be a multiplicative basis of $B$, where $m=\dim A$, and suppose that
$u_iu_j=\lambda u_k$ with $\lambda\ne0$. Then $0=\ell(u_iu_j)=\lambda\ell(u_k)$, so
$\ell(u_k)=0$ and $u_k\in A$. Hence all vectors $u_k$ that occur as targets of non-zero products
lie in $A$, and they span $B^2=A^2$.

If $\dim A^2=m$, then exactly $m$ of the $m+1$ basis vectors lie in $A$, they form a basis
$u_1,\ldots,u_m$ of $A$, and each product $u_iu_j$ is a non-zero multiple of some $u_k\in A$, that
is, of one of $u_1,\ldots,u_m$, or is zero. So $\{u_1,\ldots,u_m\}$ is a multiplicative basis of
$A$. If $A^2=0$, every basis of $A$ is multiplicative. If $m=2$ and $\dim A^2=1$, then $A$ has a
multiplicative basis: choose $e_1$ spanning $A^2$ and complete it to a basis.
\end{proof}

\noindent The proposition shows that the difficulty of Question~\ref{q:cancel} is concentrated in
the idempotent case $\varepsilon=1$: there $e$ is not in the annihilator, $B^2=A^2\oplus\C e$ (direct sum of vector spaces), and
every basis vector may occur as a target, so the counting argument of
Proposition~\ref{prop:cancel0} gives nothing. For $\varepsilon=1$ one can still use
Corollary~\ref{cor:spectral}: writing $x=a+\gamma e$ with $a\in A$ we have
$L_x=L_a\oplus(\gamma)$ and $R_x=R_a\oplus(\gamma)$, so the set of elements of $B$ without Jordan
blocks of size $\ge2$ and non-zero eigenvalue is $S(A)\oplus\C e$ (again a direct sum of vector
spaces), where $S(A)$ is the
corresponding set for $A$. If $S(A)$ is contained in a proper subspace of $A$, then
$S(A)\oplus\C e$ is contained in a proper subspace of $B$ and $B$ has no multiplicative basis. For
$A=\K A_1(1)$ we have $S(A)=\langle e_2\rangle$ (the example after
Corollary~\ref{cor:spectral}), so $A\oplus\C e$ has no multiplicative basis, and $\K A_1(1)$
itself has none; this is the extremal case in which the idempotent cannot mix with $A$.

\medskip\noindent{\bf Degenerations of algebras with a multiplicative basis.}

\begin{question}\label{q:deg}
Which algebras without a multiplicative basis arise as degenerations of algebras with one? The
Zariski closure of the set of algebras with a multiplicative basis is not contained in the set of
algebras admitting a quasi-multiplicative basis: in dimension two the two sets coincide
(Proposition~\ref{prop:quasi}) and the first one is not closed (Subsection~\ref{sec:deg}). Which
algebras of dimension $\ge3$ without a quasi-multiplicative basis arise in this way?
\end{question}

\begin{conj}\label{conj:deg}
No algebra of dimension $\ge3$ without a quasi-multiplicative basis is a degeneration of an
algebra with a multiplicative basis; that is, in every dimension $\ge3$ the closure of the set of
algebras with a multiplicative basis is contained in the set of algebras with a
quasi-multiplicative basis.
\end{conj}

\noindent The restriction to dimension $\ge3$ is necessary, and the reason is again
Proposition~\ref{prop:quasi}: $\K C(1,0)$ has a multiplicative basis and degenerates to
$\K A_1(1)$, which has no multiplicative basis (Subsection~\ref{sec:deg}) and therefore, by
Proposition~\ref{prop:quasi}, no quasi-multiplicative one either. Thus in dimension two the two
sets coincide and neither of them is closed. From dimension three on the summands $V$ and $W$ of a
quasi-multiplicative basis may both be non-trivial, and this is exactly the freedom a degeneration
creates: Example~\ref{ex:quasi} is obtained from $\K A_1(1)$ by adjoining an element $e$ with
$e^2=v_1\in V$ and $eV=Ve=0$, so the product that survives the limit is allowed to fall into the
proper subspace $V$ instead of onto a basis vector. This is why we expect the quasi-multiplicative
condition, and not the multiplicative one, to be stable under degeneration in dimension $\ge3$.

\medskip\noindent{\bf Almost strictly multiplicative bases in arbitrary dimension.}

\begin{question}\label{q:almost}
Is every finite-dimensional algebra with a multiplicative basis a degeneration of an algebra with
a strictly multiplicative basis, i.e.\ of a magma algebra $\C[S]$? Equivalently, is the set of
algebras with a multiplicative basis contained in the closure of the set of magma algebras?
\end{question}

\begin{conj}\label{conj:almost}
Every finite-dimensional algebra with a multiplicative basis is a degeneration of an algebra with
a strictly multiplicative basis.
\end{conj}

\noindent In dimension two the class of algebras with a strictly multiplicative basis consists of
$9$ isomorphism classes, while $31$ non-zero classes admit an almost strictly multiplicative
basis and all of them admit a multiplicative one (Theorem~\ref{thm:strict}; the zero algebra,
excluded as always, is the thirty-second); the algebras $\A{02}^{-1}$ and
$\A{08}^{-1}$ have a multiplicative basis and no almost strictly one, so an affirmative answer to the
question requires a genuine degeneration and cannot be achieved by rescaling the basis vectors.
The question is the ``degeneration'' version of Question~\ref{q:strict}, and a positive answer to
Question~\ref{q:strict} would imply it.

\end{document}